\documentclass[11pt,reqno]{amsart}
\usepackage[a4paper,hmargin=1.05in,vmargin=0.95in]{geometry}
\usepackage{amsmath,amssymb,amsthm,mathtools}
\usepackage{microtype}
\usepackage{xcolor}
\usepackage[colorlinks=true,linkcolor=blue!45!black,citecolor=blue!45!black,urlcolor=blue!45!black,pdftitle={Additive and multiplicative irreducibility of arithmetic sets under small perturbations},pdfauthor={Boyang Hu and Chi Hoi Yip}]{hyperref}

\newtheorem{theorem}{Theorem}[section]
\newtheorem{proposition}[theorem]{Proposition}
\newtheorem{lemma}[theorem]{Lemma}
\newtheorem{corollary}[theorem]{Corollary}
\newtheorem{conjecture}[theorem]{Conjecture}
\newtheorem*{namedconjecture}{Conjecture}
\newtheorem*{claim}{Claim}
\theoremstyle{remark}
\newtheorem{remark}[theorem]{Remark}
\newcommand{\N}{\mathbb N}
\newcommand{\Z}{\mathbb Z}
\newcommand{\Q}{\mathbb Q}
\newcommand{\Pp}{\mathcal P}
\newcommand{\M}{\mathcal M}
\newcommand{\eps}{\varepsilon}
\allowdisplaybreaks[2]

\title[Irreducibility of arithmetic sets]{Additive and multiplicative irreducibility\\ of arithmetic sets under small perturbations}
\author{Boyang Hu}
\address{Tsinghua University, Beijing, China}
\email{hby25@mails.tsinghua.edu.cn}

\author{Chi Hoi Yip}
\address{Department of Mathematics, The Hong Kong University of Science and Technology, Clear Water Bay, Hong Kong}
\email{machyip@ust.hk}
\subjclass[2020]{11B13, 11B30, 11D45, 11N36}
\keywords{Additive decomposition, multiplicative decomposition, polynomial values, shifted powers, shifted primes, sumsets, product sets}
\begin{document}
\begin{abstract}
Erd\H{o}s conjectured that if we change $o(\sqrt X)$ elements of the set of squares up to $X$, then the resulting set is still additively irreducible. We prove that any finite union of nontrivial sumsets differs from the set of squares in at least $(1-o(1))\sqrt X$ elements up to $X$. This bound is best possible. We obtain the corresponding result for polynomial sequences by proving an inverse theorem for finite sumsets.

Hajdu and S\'ark\"ozy proposed a multiplicative analogue of the conjecture of Erd\H{o}s. For each $k\ge2$, they conjectured that $\{x^k+1:x\in\N\}$ remains multiplicatively irreducible if we change $o(X^{1/k})$ elements up to $X$. We settle the remaining case $k=2$ and prove a more general result for finite unions of shifts. We also confirm their conjecture on shifted monomials, answer their question on the values of $x(y^2+2)+1$, and extend Elsholtz's results on shifts of primes and of integers with restricted prime factors to small perturbations.
\end{abstract}
\maketitle

\section{Introduction}

Let $\N$ denote the set of positive integers. We say that a set $S\subseteq\N$ is \emph{additively reducible} if we can write $S=A+B=\{a+b:a\in A,\ b\in B\}$ for some $A,B\subseteq\Z$ with $|A|,|B|\ge2$. Similarly, $S$ is \emph{multiplicatively reducible} if $S=AB=\{ab:a\in A,\ b\in B\}$ for some $A,B\subseteq\N$ with $|A|,|B|\ge2$. We call such decompositions \emph{nontrivial}. We say that $S$ is \emph{additively irreducible} if it has no nontrivial additive decomposition. We define \emph{multiplicative irreducibility} similarly. For background, we refer to the survey of Elsholtz \cite{ElsholtzSurvey}.

Let $Q=\{n^2:n\in\N\}$. It is easy to see that $Q$ is additively irreducible. Indeed, if $Q=A+B$ with $B$ infinite, two distinct elements of $A$ would give infinitely many pairs of squares with the same nonzero difference, whereas the gaps between consecutive squares tend to infinity. Erd\H{o}s made the following conjecture.

\begin{namedconjecture}[Erd\H{o}s {\cite[p.~76]{SS}, \cite[Conjecture~1.1]{HS3}}]
If we change $o(\sqrt X)$ elements of $Q$ up to $X$, then the resulting set is additively irreducible.
\end{namedconjecture}

Here we count both the elements removed and those added. For $S\subseteq\N$, write $S(X)=|S\cap[1,X]|$. We say that $R\subseteq\N$ is an \emph{$o(F(X))$ perturbation} of $S$ if
\[
 (R\triangle S)(X)=(S\setminus R)(X)+(R\setminus S)(X)=o(F(X)).
\]

S\'ark\"ozy and Szemer\'edi \cite[Theorem~II]{SS} proved that the conjecture holds if $(R\triangle Q)(X)<\sqrt X\,2^{-(3+\eps)\log X/\log\log X}$ for some $\eps>0$ and all sufficiently large $X$. For related results of a probabilistic nature, see Bienvenu \cite{Bienvenu} and Leonetti \cite{Leonetti}.

In this paper, we prove the following strengthening of the conjecture of Erd\H{o}s.

\begin{theorem}\label{thm:add-polynomial}
Let $f\in\Z[x]$ be a polynomial of degree $d\ge2$ with positive leading coefficient, and let $S=f(\N)\cap\N$ or $f(\Z)\cap\N$. If $R\subseteq\N$ is a finite union of nontrivial sumsets, then
\begin{equation}\label{eq:add-sharp}
 \liminf_{X\to\infty}\frac{(R\triangle S)(X)}{S(X)}\ge1.
\end{equation}
The constant $1$ is best possible. Moreover, for each fixed $0<\delta\le 1/d$,
\[
 (R\cap S)(X)\gg X^\delta
 \quad\Longrightarrow\quad
 (R\setminus S)(X)\gg X^\delta.
\]
\end{theorem}

Taking $f(x)=x^2$, we see that $R$ is additively irreducible if $(R\triangle Q)(X)\le(1-\eps)\sqrt X$ for some $\eps>0$ and arbitrarily large $X$. On the other hand, the sumset $Q+\{0,1\}$ differs from $Q$ in $(1+o(1))\sqrt X$ elements up to $X$, since $Q$ and $Q+1$ are disjoint. If we include $0$ among the squares, the same conclusion follows by translating both sets by $1$ and applying Theorem~\ref{thm:add-polynomial} to $f(x)=x^2+1$ on $\Z$.

The second assertion is useful even if we remove almost all the squares. Suppose, for example, that we keep only the squares of the form $n^{1000}$ and then adjoin some nonsquares to obtain a nontrivial sumset. We must have added $\gg X^{1/1000}$ nonsquares up to $X$. This is best possible up to a constant factor, as the sumset $\{n^{1000}:n\in\N\}+\{0,1\}$ shows.

\subsection*{An inverse theorem for finite sumsets}

Suppose that $A+B\subseteq Q$ and fix distinct $a,a'\in A$. For each $b\in B$, we can write $a+b=x^2$ and $a'+b=y^2$. Thus $a-a'=(x-y)(x+y)$, which gives an upper bound on $|B|$ in terms of the number of divisors of $|a-a'|$. What can we say about $|A|$ and $|B|$ if only a positive proportion of $A+B$ consists of squares?

More generally, for a finite subset $T$ of an abelian group, write
\[
 r_{T-T}(h)=|\{(x,y)\in T^2:x-y=h\}|,\qquad
 K(T)=\max\bigl(\{1\}\cup\{r_{T-T}(h):h\ne0\}\bigr).
\]
Note that $r_{T-T}(h)=|T\cap(T+h)|$. We show that if $K(T)^2=o(|T|)$ and $T$ occupies a positive proportion of a sumset, then one of the summands has bounded size.

\begin{theorem}\label{thm:finite}
Let $A,B,T$ be finite nonempty subsets of an abelian group with $T\subseteq A+B$. Write $q=|T|$, $m=\min(|A|,|B|)$ and $K=K(T)$. Suppose $M\ge1$ and $|A+B|\le Mq$. If $q>2^{15}M^6K^2$, then
\begin{equation}\label{eq:inverse}
 m<2M,\qquad |A+B|\ge mq-\tfrac12 Km^4\ge mq-8M^4K.
\end{equation}
\end{theorem}

In particular, if $K^2=o(q)$, every nontrivial sumset containing $T$ has at least $2q-O(K)$ elements. If such a sumset has $(2+o(1))q$ elements, then one of its summands has size $2$ for all sufficiently large $q$. The exponent $2$ of $K$ is best possible even in $\Z$ (Section~\ref{sec:finite-cost}). For related results in $\mathbb F_p$, see Gyarmati and S\'ark\"ozy \cite[Theorems~3 and~4]{GyS1}.

Now let $S$ be an infinite subset of $\N$ and write $K_S(X)=K(S\cap[1,X])$. In Section~\ref{sec:additive-results}, we deduce from Theorem~\ref{thm:finite} that no $o(S(X))$ perturbation of $S$ can be written as a finite union of nontrivial sumsets provided that
\begin{equation}\label{eq:add-cond}
 K_S(X)^2=o(S(X)).
\end{equation}
We obtain \eqref{eq:add-sharp} if $S(X)$ is also regularly varying. Recall that a positive function $F$ is \emph{regularly varying} of index $\beta$ if $F(\lambda X)/F(X)\to\lambda^\beta$ for each $\lambda>0$. When $\beta=0$, we say that $F$ is \emph{slowly varying}.

In Theorem~\ref{thm:add-polynomial}, $S(X)\asymp_f X^{1/d}$ and the divisibility $u-v\mid f(u)-f(v)$ gives $K_S(X)=X^{o(1)}$ (Lemma~\ref{lem:poly-diff}). For \eqref{eq:add-sharp}, we verify the weaker hypothesis \eqref{eq:no-concentration} directly.

\subsection*{Multiplicative decompositions of shifted powers}

Hajdu and S\'ark\"ozy studied multiplicative decompositions of polynomial sequences in a series of three papers \cite{HS1,HS2,HS3}. Note that $Q$ is multiplicatively reducible since $Q=\{1,4\}Q$. On the other hand, they showed that $Q+1$ remains multiplicatively irreducible after finitely many changes. They call an infinite set with this property \emph{totally $m$-primitive} \cite[Definition~1.6]{HS3}. Motivated by the conjecture of Erd\H{o}s, they proposed the following multiplicative analogue.

\begin{namedconjecture}[Hajdu and S\'ark\"ozy {\cite[Conjecture~1.2]{HS3}}]
Let $k\ge2$ be an integer. If we change $o(X^{1/k})$ elements of $\{x^k+1:x\in\N\}$ up to $X$, then the resulting set is multiplicatively irreducible.
\end{namedconjecture}

In their formulation, $x=0$ is also allowed and the resulting set is required to be totally $m$-primitive. The two formulations are equivalent since finitely many further changes preserve the hypothesis.

For $k\ge2$, $n\in\Z\setminus\{0\}$ and a finite nonempty set $H\subseteq\Z\setminus\{0\}$, write
\[
 \M_{k,n}=\{x^k+n:x\in\N\}\cap\N,\qquad
 \M_{k,H}=\bigcup_{n\in H}\M_{k,n}.
\]
For each fixed $\eps>0$, Hajdu and S\'ark\"ozy \cite[Theorem~2.1]{HS3} proved that their conjecture holds if $o(X^{1/k})$ is replaced by
\[
 o\left(X^{1/k}\exp\left(-(\log 2+\eps)\frac{\log X}{\log\log X}\right)\right).
\]
Subsequently, the second author \cite{YipPerturb} proved the conjecture for $k\ge3$ and, more generally, for $\M_{k,n}$ with $n\ne0$. We settle the remaining case $k=2$ and allow finite unions of shifted powers as well as finite unions of product sets.

\begin{theorem}\label{thm:shifts}
Let $k\ge2$ be an integer and let $H$ be a finite nonempty set of nonzero integers. If we change $o(X^{1/k})$ elements of $\M_{k,H}$ up to $X$, then the resulting set cannot be written as a finite union of nontrivial product sets.
\end{theorem}

It is instructive to compare the two results for $Q+1$. By Theorem~\ref{thm:add-polynomial}, we have to change at least $(1-o(1))\sqrt X$ elements up to $X$ to obtain a nontrivial sumset. However, given $\eps>0$, we can obtain a nontrivial product set by adjoining at most $\eps\sqrt X$ elements up to $X$. Indeed, take $\{1,q\}(Q+1)$ with $q\ge2$ and $q^{-1/2}\le\eps$.

One difficulty with shifted squares is that a given quotient can occur infinitely often. For example, $(u^2+1)/(v^2+1)=2$ is equivalent to the Pell equation $u^2-2v^2=1$. It turns out that a bound on the number of occurrences in a suitable interval suffices. Suppose that $rb=u^k+n$ and $sb=v^k+n$, where $r,s$ are distinct positive integers with $1/2\le r/s\le2$. Then
\[
 \left(\frac uv\right)^k-\frac rs=\frac{n(r-s)}{sv^k}.
\]
If $V\le v<2V$, then all the fractions $u/v$ lie in an interval of length $O_{k,n}(V^{-k})$. Since two distinct such fractions differ by at least $1/(4V^2)$, there are only $O_{k,n}(1)$ possibilities for $u/v$, even when $k=2$. Moreover, $u/v$ uniquely determines $v$, and hence $b$. Applying this observation to each interval $Y\le b<2Y$, where $v\asymp_{k,n}(sY)^{1/k}$ for $Y$ sufficiently large, gives $O_{k,n}(\log(2X))$ choices for $b\le X$. We prove a more general estimate in Lemma~\ref{lem:spacing}.

A new difficulty arises when we consider more than one shift. For example, observe that
\[
 4(x^2+1)=(2x)^2+4,\qquad \{1,4\}\M_{2,1}\subseteq\M_{2,\{1,4\}}.
\]
This product set contains all of $\M_{2,1}$ and asymptotically half of $\M_{2,4}$. More generally, let $n_*\in H$ have maximal absolute value. We show in Corollary~\ref{cor:maxshift} that if $P$ is a nontrivial product set with $(P\setminus\M_{k,H})(X)=o(X^{1/k})$, then
\[
 (P\cap\M_{k,n_*})(X)\le(1/2+o(1))X^{1/k}.
\]
The above example shows that $1/2$ is best possible. To deal with finite unions of product sets, we need a further observation. Among the terms $t^k+n_*\le X$ with $t\in\N$ and $\gcd(t,|n_*|)=1$, only $o(X^{1/k})$ belong to $P$. This remains true for any fixed finite union, whereas these terms have positive relative density in $\M_{k,n_*}$.

\subsection*{Multiplicative decompositions of subsets}

For a single shift $S=\M_{k,n}$, we can say more. Let $F(X)=X^{1/k}$. We show that every finite union $R$ of nontrivial product sets satisfies
\begin{equation}\label{eq:positive}
 (R\setminus S)(X)=o(F(X))\quad\Longrightarrow\quad R(X)=o(F(X)).
\end{equation}
In other words, if $R$ has only $o(X^{1/k})$ elements outside $S$ up to $X$, then $R$ itself has only $o(X^{1/k})$ elements up to $X$. For $S=\M_{k,H}$, we show in Theorem~\ref{thm:nonres} that \eqref{eq:positive} holds precisely when no ratio of distinct elements of $H$ is a $k$-th power in $\Q_{>0}$.

We shall also prove \eqref{eq:positive} for several other choices of $S$ and $F$. The advantage of this formulation is that it applies to subsets of $S$. Indeed, suppose that $T\subseteq S$ and $\limsup_{X\to\infty} T(X)/F(X)>0$. If $R$ is an $o(F(X))$ perturbation of $T$, then $(R\setminus S)(X)=o(F(X))$ and $R(X)=T(X)+o(F(X))$. Thus $R$ cannot be a finite union of nontrivial product sets.

Suppose now that $0<C=\limsup_{X\to\infty}S(X)/F(X)<\infty$ and $F$ is regularly varying of index $\beta>0$. For any integer $q\ge2$, the product set $R=\{1,q\}S$ satisfies
\[
 \limsup_{X\to\infty}\frac{(R\triangle S)(X)}{F(X)}
 \le \limsup_{X\to\infty}\frac{S(X/q)}{F(X)}=Cq^{-\beta}.
\]
Since $Cq^{-\beta}\to0$ as $q\to\infty$, we cannot replace $o(F(X))$ by $\eps F(X)$ for any fixed $\eps>0$. For a single shift of the $k$-th powers, this is the construction in \cite{YipPerturb}.

\subsection*{Shifted monomials and polynomial value sets}

Hajdu and S\'ark\"ozy \cite[Section~4, Conjecture~1]{HS2} conjectured that for any $k,\ell\ge2$, the set $\{x^ky^\ell+1:x,y\in\N\}$ remains multiplicatively irreducible under finite changes. They singled out the case $x^2y^3+1$. For each fixed $y$, there are at most $\sqrt X/y^{3/2}$ choices of $x$ with $x^2y^3+1\le X$. Thus by restricting $y$ to $[1,Y]$ we miss only $O(\sqrt{X/Y})$ values up to $X$. This leads us to the following theorem.

\begin{theorem}\label{thm:dilations}
Let $k\ge2$ and $n\ne0$ be integers. Let $C$ be a nonempty subset of $\N$ such that
\begin{equation}\label{eq:summable}
 \sum_{c\in C}c^{-1/k}<\infty.
\end{equation}
Put $S=\{cx^k+n:c\in C,\ x\in\N\}\cap\N$. For every finite union $R$ of nontrivial product sets,
\[
 (R\setminus S)(X)=o(X^{1/k})\quad\Longrightarrow\quad R(X)=o(X^{1/k}).
\]
In particular, if we change $o(X^{1/k})$ elements of $S$ up to $X$, then the resulting set cannot be written as a finite union of nontrivial product sets.
\end{theorem}

By grouping together the variables with the smallest exponent, we deduce the following generalization of the conjecture.

\begin{corollary}\label{cor:monomial}
Fix integers $k_1,\ldots,k_m\ge2$ and $n\ne0$. Put $q=\min_i k_i$ and let
\[
 S=\{x_1^{k_1}\cdots x_m^{k_m}+n:x_1,\ldots,x_m\in\N\}\cap\N.
\]
If we change $o(X^{1/q})$ elements of $S$ up to $X$, then the resulting set cannot be written as a finite union of nontrivial product sets. More generally, \eqref{eq:positive} holds with $F(X)=X^{1/q}$.
\end{corollary}

Recall that a positive integer $m$ is said to be \emph{powerful} if $p^2\mid m$ whenever $p$ is a prime divisor of $m$. Since the powerful numbers are precisely the integers of the form $x^2y^3$ with $x,y\in\N$, Corollary~\ref{cor:monomial} shows that any nonzero shift of the powerful numbers remains multiplicatively irreducible under $o(\sqrt X)$ perturbations.

We next consider polynomials in one variable. In view of Theorem~\ref{thm:add-polynomial}, it is natural to ask whether a similar result holds for multiplicative decompositions. There is an obvious exception. If $f(x)=a(bx+c)^d$, where $a,b,c$ are integers with $a,b>0$, then $(b+1)^df(x)=f((b+1)x+c)$. Consequently, writing $V_f=f(\Z)\cap\N$, we have $V_f=\{1,(b+1)^d\}V_f$. Hajdu and S\'ark\"ozy \cite{HS1,HS2} showed that this is the only exception if we allow finitely many changes. We prove that the same is true for small perturbations.

\begin{theorem}\label{thm:polynomial}
Let $f\in\Z[x]$ have degree $d\ge2$ and positive leading coefficient. Suppose that
\begin{equation}\label{eq:exceptional}
 f(x)\ne a(bx+c)^d
\end{equation}
for all integers $a,b,c$ with $a,b>0$. Put $V_f=f(\Z)\cap\N$. For every finite union $R$ of nontrivial product sets,
\[
 (R\setminus V_f)(X)=o(X^{1/d})\quad\Longrightarrow\quad R(X)=o(X^{1/d}).
\]
In particular, no $o(X^{1/d})$ perturbation of $V_f$ can be written as a finite union of nontrivial product sets.
\end{theorem}

We remark that certain sparse subsets of $V_f$ are irreducible for both operations even after small perturbations. Suppose that $f$ satisfies \eqref{eq:exceptional} and $T\subseteq V_f$ with $T(X)\sim F(X)$, where $F$ is regularly varying of positive index as in Section~\ref{sec:count}. Examples include $X^{1/d}/\log(2X)$ and $X^\beta$ with $0<\beta<1/d$. Then $K_T(X)\le K_{V_f}(X)=X^{o(1)}$, and the proof of Theorem~\ref{thm:polynomial} gives \eqref{eq:positive} for $V_f$ with this $F$. Thus every $o(F(X))$ perturbation of $T$ is both additively and multiplicatively irreducible.

\subsection*{Sums of two powers}

Hajdu and S\'ark\"ozy \cite[Problem~5]{HS3} asked whether the positive values of $x^k+y^\ell+1$ for $x,y\in\Z$ remain multiplicatively irreducible after finitely many changes. We answer their question in the affirmative for distinct even exponents and for $k=\ell=2$. For nonnegative $x,y$, we can treat any two distinct exponents $k,\ell\ge2$.

\begin{theorem}\label{thm:mixed}
Let $2\le k<\ell$ be integers, $n\in\Z\setminus\{0\}$ and $\sigma=1/k+1/\ell$. Put
\[
 S=\{x^k+y^\ell+n:x,y\in\Z_{\ge0}\}\cap\N.
\]
Then $S(X)\sim c_{k,\ell}X^\sigma$, where $c_{k,\ell}=\int_0^1(1-t^\ell)^{1/k}\,dt$. For every finite union $R$ of nontrivial product sets,
\[
 (R\setminus S)(X)=o(X^\sigma)\quad\Longrightarrow\quad R(X)=o(X^\sigma).
\]
In particular, no $o(X^\sigma)$ perturbation of $S$ can be written as a finite union of nontrivial product sets.
\end{theorem}

When $k$ and $\ell$ are even, allowing negative values of $x$ and $y$ does not change $S$. Note also that the assumption $n\ne0$ is necessary, since $2^{k\ell}(x^k+y^\ell)=(2^\ell x)^k+(2^k y)^\ell$. We shall deal with the case $k=\ell=2$ separately in Section~\ref{sec:prescribed}, where we prove \eqref{eq:positive} with $F(X)=X/\sqrt{\log X}$.

As an application, we can easily construct sumsets which remain multiplicatively irreducible under small perturbations. Choose $M\in\N$ with $M^k+M^\ell+n>0$. By requiring that $x,y\ge M$, we remove at most $O_M(X^{1/k}+X^{1/\ell})=o(X^\sigma)$ elements of $S$ up to $X$. It follows from Theorem~\ref{thm:mixed} that the sumset
\[
 \{x^k:x\in\N,\ x\ge M\}+\{y^\ell+n:y\in\N,\ y\ge M\}
\]
remains multiplicatively irreducible under $o(X^\sigma)$ perturbations.

\subsection*{Shifted primes and almost primes}

Let $\Pp$ be the set of primes. Ostmann's inverse Goldbach conjecture asserts that $\Pp$ remains additively irreducible under finite changes. Elsholtz \cite[Theorem~1.11 and Remark~1.12]{Elsholtz} proved a multiplicative analogue. If $T\subseteq\Pp$ satisfies $T(X)(\log X)^2/X\to\infty$ and $c$ is a nonzero integer, then $(T+c)\cap\N$ remains multiplicatively irreducible after finitely many changes. We extend his result to small perturbations and to almost primes.

For each positive integer $n$, let $\Omega(n)$ denote the number of prime factors of $n$, counted with multiplicity. For integers $k\ge1$ and $c$, write
\[
 S_{k,c}=\{n+c:n\in\N,\ \Omega(n)=k\}\cap\N,\qquad
 F_{k,\gamma}(X)=X\left(\frac{(\log\log X)^{k-1}}{\log X}\right)^\gamma
 \quad(X\ge3).
\]
Note that $S_{1,c}=(\Pp+c)\cap\N$. By a classical theorem of Landau (see, for example, \cite{Tenenbaum}), $S_{k,c}(X)\sim F_{k,1}(X)/(k-1)!$.

\begin{theorem}\label{thm:primes}
Fix integers $k\ge1$ and $c\ne0$. For every $1\le\gamma<2$ and every finite union $R$ of nontrivial product sets,
\[
 (R\setminus S_{k,c})(X)=o(F_{k,\gamma}(X))
 \quad\Longrightarrow\quad R(X)=o(F_{k,\gamma}(X)).
\]
In particular, no $o(F_{k,1}(X))$ perturbation of $S_{k,c}$ can be written as a finite union of nontrivial product sets.
\end{theorem}

For $\gamma=1$, Theorem~\ref{thm:primes} allows $o(X/\log X)$ changes up to $X$ for shifted primes and $o(X\log\log X/\log X)$ for shifted semiprimes. When $k\ge2$, the shift is essential since $S_{k,0}=\Pp S_{k-1,0}$.

For $1<\gamma<2$, we may consider subsets of relative density zero in $S_{k,c}$. Indeed, if $T\subseteq S_{k,c}$ and $T(X)\asymp F_{k,\gamma}(X)$, every $o(T(X))$ perturbation of $T$ is multiplicatively irreducible. For $\gamma=2$, Proposition~\ref{prop:exactprime} gives the implication in Theorem~\ref{thm:primes} with $O$ in place of $o$ on both sides.

In the same paper, Elsholtz \cite[Theorem~1.13]{Elsholtz} considered the set of positive integers all of whose prime factors belong to a given set $\mathcal T$ of primes. He showed that each nonzero shift of this set remains multiplicatively irreducible under finite changes provided that
\begin{equation}\label{eq:app-prime-density}
 \#\{p\le X:p\in\mathcal T\}
 =\tau\frac{X}{\log X}+O\left(\frac{X}{(\log X)^2}\right)
 \qquad (0<\tau<1).
\end{equation}
We extend his result to small perturbations. It turns out that we only need an estimate for the sum of the reciprocals of the primes in $\mathcal T$.

\begin{theorem}\label{thm:app-prescribed}
Let $\mathcal T\subseteq\Pp$ satisfy
\begin{equation}\label{eq:prescribed-harmonic}
 \sum_{\substack{p\le X\\p\in\mathcal T}}\frac1p
 =\tau\log\log X+O(1)
\end{equation}
for some $0<\tau<1$. Fix an integer $c\ne0$ and put
\[
 S=\{m+c:m\in\N,\ p\mid m\Rightarrow p\in\mathcal T\}\cap\N,
 \qquad F(X)=\frac{X}{(\log(2X))^{1-\tau}}.
\]
For every finite union $R$ of nontrivial product sets,
\[
 (R\setminus S)(X)=o(F(X))\quad\Longrightarrow\quad R(X)=o(F(X)).
\]
In particular, no $o(F(X))$ perturbation of $S$ can be written as a finite union of nontrivial product sets.
\end{theorem}

For example, taking $\mathcal T$ to be the set of primes congruent to $1$ modulo $4$, we can change $o(X/\sqrt{\log X})$ elements of $S$ up to $X$.

Note that \eqref{eq:app-prime-density} implies \eqref{eq:prescribed-harmonic} by partial summation. Moreover, under the assumption \eqref{eq:app-prime-density}, Wirsing's theorem \cite{Wirsing} gives $S(X)\sim C_{\mathcal T}F(X)$ for some $C_{\mathcal T}>0$. Under the weaker assumption \eqref{eq:prescribed-harmonic}, we shall show that $0<\limsup_{X\to\infty}S(X)/F(X)<\infty$, which suffices for the last assertion of Theorem~\ref{thm:app-prescribed}.

\subsection*{Polynomials linear in one variable}

Finally, Hajdu and S\'ark\"ozy \cite[Problem~4]{HS3} asked whether the set of positive values of $x(y^2+2)+1$ for $x,y\in\Z$ remains multiplicatively irreducible after finitely many changes. Observe that by taking $y=0$, we obtain the set $B$ of odd positive integers. Since $B=\{1,3\}B$ and $B(X)\sim X/2$, we cannot hope to prove \eqref{eq:positive} with $F(X)=X$.

More generally, let $g\in\Z[y]$ be of degree at least two. The set of positive values of $xg(y)+1$ is given by
\[
 S=\bigcup_{c\in C}(1+c\Z_{\ge0}),\qquad
 C=\{|g(y)|:y\in\Z,\ g(y)\ne0\}.
\]
As in \eqref{eq:summable}, we have $\sum_{c\in C}1/c<\infty$. However, every nonempty finite union $U$ of these arithmetic progressions is multiplicatively reducible. Indeed, $U=\{1,1+L\}U$, where $L$ is the least common multiple of their common differences. For the full union, the answer depends on whether $g$ assumes its fixed divisor up to sign.

\begin{theorem}\label{thm:fixed-divisor}
Let $g\in\Z[y]$ have degree at least two. Put
\[
 D=\gcd\{g(y):y\in\Z\},\qquad S=\{xg(y)+1:x,y\in\Z\}\cap\N.
\]
Then $S$ remains multiplicatively irreducible under finite changes if and only if $|g(y)|\ne D$ for all $y\in\Z$. In this case, for every fixed nontrivial product set $AB$,
\begin{equation}\label{eq:distance}
 (S\triangle AB)(X)\gg_{S,A,B} \frac{X}{\log X}
\end{equation}
for all sufficiently large $X$.
\end{theorem}

Taking $g(y)=y^2+2$, we have $D=1$ since $g(0)=2$ and $g(1)=3$. On the other hand, $g(y)\ge2$ for all $y\in\Z$. Thus Theorem~\ref{thm:fixed-divisor} answers the question of Hajdu and S\'ark\"ozy in the affirmative even if we allow $o(X/\log X)$ changes up to $X$. In Theorem~\ref{thm:general-linear}, we allow $g$ to be a polynomial in several variables satisfying the growth condition \eqref{eq:thin} and replace $1$ by a nonzero integer coprime to every nonzero value of $g$ (see also \cite[Problems~2--4]{HS3}).

\subsection*{Outline of the proofs}

One ingredient common to our proofs of Theorems~\ref{thm:add-polynomial} and~\ref{thm:shifts} is the K\H{o}v\'ari--S\'os--Tur\'an theorem. Consider the bipartite graph with vertex classes $A$ and $B$ in which $a$ and $b$ are adjacent if $a+b\in S$. For distinct $a,a'\in A$, each common neighbor $b$ gives a representation of $a-a'$ as a difference of two elements of $S$. Similarly, if we join $a$ and $b$ whenever $ab\in S$, each common neighbor gives a representation of $a/a'$ as a quotient.

In the additive problem, $|A||B|$ may be much larger than $|A+B|$. In Section~\ref{sec:finite}, we use a variant of an argument of Petridis \cite{Petridis} to bound $|A'||B'|$ for suitable subsets $A'\subseteq A$ and $B'\subseteq B$ that retain many edges. This gives Theorem~\ref{thm:finite}, from which we deduce Theorem~\ref{thm:add-polynomial} in Section~\ref{sec:additive-results}.

In Section~\ref{sec:count}, we give a sufficient condition for \eqref{eq:positive} in terms of the number of common neighbors. We apply it to polynomial sequences in Sections~\ref{sec:shifts} and~\ref{sec:mixed} and to shifted primes and almost primes in Section~\ref{sec:sieve}. For Theorem~\ref{thm:app-prescribed}, we also need to account for products with many representations. In Section~\ref{sec:one-variable}, we prove Theorem~\ref{thm:fixed-divisor} by considering multiples of primes. We conclude with a conjecture on the inverse Goldbach problem in Section~\ref{sec:additive}.

\section{A finite inverse theorem for sumsets}\label{sec:finite}

In this section, we prove Theorem~\ref{thm:finite}. Let $T\subseteq A+B$ with $|T|=q$, $K(T)=K$ and $|A+B|\le Mq$. For each $t\in T$, choose one representation $t=a_t+b_t$ with $a_t\in A$ and $b_t\in B$. Consider the bipartite graph $G$ with vertex classes $A$ and $B$ and edge set $\{(a_t,b_t):t\in T\}$. Thus $G$ has exactly $q$ edges. Any two distinct vertices in the same class have at most $K$ common neighbors, since each such neighbor gives a representation of their difference in $T-T$.

The difficulty in applying the K\H{o}v\'ari--S\'os--Tur\'an theorem directly to $G$ is that we have an upper bound on $|A+B|$, whereas the estimate involves $|A||B|$. The main step is to find $A'\subseteq A$ and $B'\subseteq B$ such that $|A'||B'|\le8M^2q$ and the subgraph induced by $A'$ and $B'$ has at least $q/2$ edges.

\subsection{Preliminary lemmas}

We use the following form of the K\H{o}v\'ari--S\'os--Tur\'an theorem \cite{KST} here and in Section~\ref{sec:count}. For applications to sumsets, see Erd\H{o}s and Newman \cite[Theorem~3]{EN} and Shkredov \cite[Lemma~7]{Shkredov}.

\begin{lemma}\label{lem:graph}
Let $G$ be a bipartite graph with vertex classes of sizes $p$ and $r$, and let $e$ be its number of edges. Suppose that for some integer $h\ge1$ and some $L\ge0$, any $h$ distinct vertices in the first class have at most $L$ common neighbors. Then
\begin{equation}\label{eq:graph}
 e\le(h-1)r+p r^{1-1/h}L^{1/h}.
\end{equation}
If $h=2$ and $p\le r$, then
\begin{equation}\label{eq:graph-two}
 e(e-r)\le L(pr)^{3/2}.
\end{equation}
\end{lemma}

\begin{proof}
For $h=1$, \eqref{eq:graph} follows by summing degrees. For $p<h$ or $r=0$, use $e\le pr$. In the remaining cases, the hypothesis excludes a complete bipartite graph with $h$ vertices in the first class and $\lfloor L\rfloor+1$ in the second. Thus \cite[Lemma~4.1]{HS3} with $(m,n;s,t)=(r,p;\lfloor L\rfloor+1,h)$ gives \eqref{eq:graph} with $p-h+1$ in place of $p$.

For $h=2$, let $d_v$ be the degrees in the second class. If $p\le r$, Cauchy--Schwarz and a count of ordered pairs of distinct neighbors give
\[
 e(e-r)\le r\sum_v d_v(d_v-1)\le rLp(p-1)\le L(pr)^{3/2}.\qedhere
\]
\end{proof}

We also need two lower bounds for the size of a sumset.

\begin{lemma}\label{lem:packing}
Let $T$ be a finite nonempty subset of an abelian group with $|T|=q$ and $K(T)\le K$. For every finite nonempty subset $U$ of the same group,
\begin{equation}\label{eq:expand}
 |T+U|\ge \frac{q^2|U|}{q+K|U|}.
\end{equation}
If $T\subseteq A+B$ and $|A|=m$, then
\begin{equation}\label{eq:pack}
 |A+B|\ge mq-\tfrac12 Km^4.
\end{equation}
\end{lemma}

\begin{proof}
There are $q|U|$ solutions to $t+u=t'+u'$ with $t,t'\in T$ and $u=u'\in U$. For each pair of distinct $u,u'\in U$, we have $t-t'=u'-u\ne0$, so there are at most $K$ choices for $(t,t')$. Thus, by Cauchy--Schwarz, $q^2|U|^2\le |T+U|(q|U|+K|U|(|U|-1))$, which implies \eqref{eq:expand}.

To prove \eqref{eq:pack}, write $t=a_t+b_t$ for each $t\in T$ as above. Since $P_t=A+b_t$ is a subset of $A+B$ of size $m$, it suffices to show that $\sum_{t\ne t'}|P_t\cap P_{t'}|\le Km^4$, where the sum is over ordered pairs. Indeed, if $a+b_t=a'+b_{t'}$ with $t\ne t'$, then
\[
 t-t'=a_t-a_{t'}+a'-a\ne0.
\]
For each choice of $(a_t,a_{t'},a',a)\in A^4$, there are at most $K$ choices for $(t,t')$. Once these are fixed, the common element $a+b_t$ is uniquely determined. This proves the desired bound on the sum of the pairwise intersections, and \eqref{eq:pack} follows by inclusion--exclusion.
\end{proof}

\subsection{Proof of Theorem~\ref{thm:finite}}

The following variant of an argument of Petridis \cite[Proposition~2.1]{Petridis} allows us to choose $B'=B\setminus D$. The first inequality bounds $|B'|$, and the second will help us bound the number of edges lost when we remove $D$.

\begin{lemma}\label{lem:petridis}
Let $A,B$ be finite subsets of an abelian group and let $\lambda>0$. Choose $D\subseteq B$, possibly empty, maximizing $\lambda|D|-|A+D|$. Then
\[
 \lambda|B\setminus D|\le |A+B|,\qquad
 |A+D+U|\le\lambda|D+U|
\]
for every finite set $U$.
\end{lemma}

\begin{proof}
Put $f(X)=|A+X|-\lambda|X|$. Since $D$ minimizes $f$ among subsets of $B$, comparing $D$ with $B$ gives $\lambda|B\setminus D|\le |A+B|-|A+D|$.

To prove the second inequality, we show that adjoining a translate of $D$ to any finite set $X$ cannot increase $f(X)$. Indeed, $X\cap(D+u)$ is a translate of a subset of $D$, so $f(X\cap(D+u))\ge f(D)=f(D+u)$. By the submodularity of $f$ (see Tao \cite[Lemma~2.1]{TaoDoubling}),
\[
 f(X\cup(D+u))\le f(X)+f(D+u)-f(X\cap(D+u))\le f(X).
\]
Starting with $\varnothing$ and adjoining $D+u$ for each $u\in U$ gives $f(D+U)\le f(\varnothing)=0$.
\end{proof}

\begin{proof}[Proof of Theorem~\ref{thm:finite}]
Let $G$ be the bipartite graph defined at the beginning of this section. Without loss of generality, assume that $|B|\ge |A|=m$. Suppose, for the sake of contradiction, that $m\ge2M$. It follows from \eqref{eq:pack} and the assumption $|A+B|\le Mq$ that
\[
 \tfrac12 mq\le(m-M)q\le\tfrac12 Km^4.
\]
In particular, $Km^3\ge q>2^{15}M^6K^2$, so $m>32M^2$.

\begin{claim}
There exist $A'\subseteq A$ and $B'\subseteq B$ such that the number $e$ of edges of $G$ between $A'$ and $B'$ satisfies
\begin{equation}\label{eq:many-sums}
 e\ge q/2,\qquad |A'||B'|\le8M^2q,\qquad
 r=\max(|A'|,|B'|)<q/4.
\end{equation}
\end{claim}

\begin{proof}[Proof of the claim]
\renewcommand{\qedsymbol}{$\blacksquare$}
We first reduce the size of $B$ to at most $w$ while losing at most $q/4$ edges, where
\[
 u=\min\{m,\sqrt{8M^2q}\},\qquad w=8M^2q/u.
\]
Note that $u\le w$ and $u>32M^2$, so $w<q/4$. We shall also use the inequality $Ku\le K\sqrt{8M^2q}<q/4$.

Applying Lemma~\ref{lem:petridis} with $\lambda=u/(8M)$ and setting $B'=B\setminus D$, we obtain
\[
 |B'|\le |A+B|/\lambda\le w,\qquad
 |A+D+A|\le\lambda|A+D|\le qu/8.
\]
Thus it remains to bound the number of edges incident with vertices of $D$. Each such edge represents a different element of $T'=T\cap(A+D)$. If $t=|T'|>q/4$, then by \eqref{eq:expand}, $|A|\ge u$ and $Ku<t$, we have
\[
 |T'+A|\ge\frac{t^2|A|}{t+K|A|}\ge\frac{t^2u}{t+Ku}>\frac{qu}{8},
\]
a contradiction since $T'+A\subseteq A+D+A$. Thus at most $q/4$ edges have an endpoint in $B\setminus B'$.

Interchanging $A$ and $B$ and using the same $\lambda$, we obtain $A'\subseteq A$ with $|A'|\le w$ such that at most $q/4$ edges have an endpoint in $A\setminus A'$. Thus there are at least $q/2$ edges between $A'$ and $B'$. Since $|A'|\le\min(m,w)=u$, we have $|A'||B'|\le uw=8M^2q$, as desired.
\end{proof}

Applying Lemma~\ref{lem:graph} to the subgraph induced by $A'$ and $B'$, with the smaller vertex class taken first, we obtain from \eqref{eq:graph-two} and \eqref{eq:many-sums} that
\[
 \frac{q^2}{8}<e(e-r)\le K(|A'||B'|)^{3/2}
 \le K(8M^2q)^{3/2}<\frac{q^2}{8},
\]
where the last inequality follows from $q>2^{15}M^6K^2$. This contradiction shows that $m<2M$. The remaining inequalities in \eqref{eq:inverse} follow from \eqref{eq:pack}.
\end{proof}

\subsection{Sharpness and bounds for the symmetric difference}\label{sec:finite-cost}

We first give two examples illustrating the dependence on $K$ and $M$ in Theorem~\ref{thm:finite}. Both examples are based on a construction of Erd\H{o}s and Newman \cite[pp.~424--425]{EN}. Given a bipartite graph, label its vertices by distinct powers of $5$. Denote the sets of labels in the two vertex classes by $A$ and $B$, and let $T=\{a+b:(a,b)\text{ is an edge}\}$.

Observe that each element of $A+B$ has a unique representation. Moreover, if two edges have no common endpoint, the difference of the corresponding sums determines the ordered pair of edges. If they share an endpoint, the difference determines the other two vertices, and each common neighbor of these vertices gives one representation. Indeed, a linear combination of distinct powers of $5$ with coefficients in $\{-2,-1,0,1,2\}$ can be zero only if all the coefficients are zero.

For our first example, take the complete bipartite graph with $k\ge2$ vertices in each class. Then $T=A+B$, $|T|=k^2$ and $K(T)=k$. Thus we cannot decrease the exponent of $K$ in Theorem~\ref{thm:finite}, even when $M=1$.

For our second example, fix a prime $p$ and take two copies of $\mathbb F_p^d\times\mathbb F_p$, where $d\ge1$. Join $(a,b)$ to $(x,y)$ if $a\cdot x+b=y$. Each vertex has $p^d$ neighbors. Two distinct vertices in the same class have either $0$ or $p^{d-1}$ common neighbors, according as the resulting linear equation is inconsistent or has a nonzero coefficient. Thus
\[
 |A|=|B|=p^{d+1},\qquad |T|=p^{2d+1},\qquad |A+B|=p|T|,\qquad K(T)=p^{d-1}.
\]
Letting $d$ grow shows that a hypothesis $|T|>C_M K(T)^2$ forcing a summand of bounded size must have $C_p\ge p^3$.

We conclude with a consequence of Theorem~\ref{thm:finite} which we shall use to pass from finite to infinite sets.

\begin{corollary}\label{cor:cost}
Let $T$ be a finite subset of an abelian group, $N=|T|\ge2$ and $K=K(T)$. Every finite nontrivial sumset $P=A+B$ satisfies
\begin{equation}\label{eq:edits}
 |P|\le 2|P\setminus T|+2^{21}K^2,\qquad
 |P\triangle T|\ge N-2^{21}K^2.
\end{equation}
If $N>2^{21}K^2$, every such $P$ containing $T$ has size at least $2N-8K$. Along any sequence with $K^2=o(N)$, the minimum of $|P\triangle T|$ is $N+o(N)$ and the minimum of $|P|$ subject to $T\subseteq P$ is $(2+o(1))N$. Moreover, if $K(T)^2=o(N)$, $T\subseteq P$ and $|P|\le(3-\eps)N$ for some fixed $\eps>0$, then $\min(|A|,|B|)=2$ for all sufficiently large $N$.
\end{corollary}

\begin{proof}
Let $F=P\cap T$, $q=|F|$ and $e=|P\setminus T|$. Since $|P|=q+e$, the first inequality in \eqref{eq:edits} is immediate if $q\le2^{21}K^2$ or $|P|>2q$. Thus we may assume that $q>2^{21}K^2$ and $|P|\le2q$. Applying Theorem~\ref{thm:finite} to $F\subseteq A+B$ with $M=2$, we have $m=\min(|A|,|B|)<4$. If $m=3$, then \eqref{eq:inverse} gives $|P|\ge3q-81K/2>2q$, a contradiction. Hence $m=2$ and $|P|\ge2q-8K$. Equivalently, $|P|\le2e+8K$. The second inequality in \eqref{eq:edits} follows from the identity $|P\triangle T|=N-|P|+2e$. Note also that if $T\subseteq P$ and $N>2^{21}K^2$, then $|P|\ge2N-8K$.

For the upper bounds, take distinct $t,u\in T$ and put $h=u-t$. The sumset $\{t,u\}+\{0,h\}$ differs from $T$ in at most $N-1$ elements, while $T+\{0,h\}$ contains $T$ and has at most $2N-1$ elements. Finally, if $K^2=o(N)$, $T\subseteq P$ and $|P|\le(3-\eps)N$, Theorem~\ref{thm:finite} with $M=3$ gives $m<6$ and $mN\le(3-\eps)N+O(K)$ for large $N$. Hence $m=2$.
\end{proof}

For a \emph{Sidon set} $T$, each nonzero difference has at most one representation $x-y$ with $x,y\in T$. Thus $K(T)=1$ and the two minima are $N+O(1)$ and $2N+O(1)$. For perturbations in $\mathbb F_p$, see Gyarmati and S\'ark\"ozy \cite{GyS2}.

\section{Additive irreducibility under perturbations}\label{sec:additive-results}

In this section, we deduce Theorem~\ref{thm:add-polynomial} from Theorem~\ref{thm:finite}. Throughout the section, whenever we write a nonempty subset of $\N$ as $A+B$, we may assume that $A,B\subseteq\Z_{\ge0}$. Indeed, both $A$ and $B$ are bounded below, so we can replace them by $A-\min A$ and $B+\min A$, respectively.

\subsection{From finite sumsets to infinite sumsets}

For $U\subseteq\Z_{\ge0}$, write $U_X=U\cap[0,X]$. Let $P=A+B\subseteq\N$ with $|A|,|B|\ge2$. Since $P_X$ need not be a nontrivial sumset, we truncate the two summands separately. As the elements of $A$ and $B$ are nonnegative, we have
\begin{equation}\label{eq:trunc}
 P_X\subseteq A_X+B_X\subseteq P_{2X}.
\end{equation}
For all sufficiently large $X$, both $A_{X/2}$ and $B_{X/2}$ contain at least two elements. By \eqref{eq:trunc}, their sumset contains $P_{X/2}$ and is contained in $P_X$. Let $S\subseteq\N$ with $|S_X|\ge2$. Applying \eqref{eq:edits} in Corollary~\ref{cor:cost} to $A_{X/2}+B_{X/2}$ and $S_X$, we obtain
\[
 P(X/2)\le 2^{21}K_S(X)^2+2(P\setminus S)(X).
\]
Thus, if $R=\bigcup_{i=1}^J P_i$ is a finite union of nontrivial sumsets, then for all sufficiently large $X$,
\begin{equation}\label{eq:extra}
 R(X/2)\le 2^{21}J K_S(X)^2+2J(R\setminus S)(X).
\end{equation}
This also holds when $|S_X|<2$, since then $R(X/2)\le 1+(R\setminus S)(X)$.

For positive $F$ with $F(2X)\ll F(X)$ and $K_S(X)^2=o(F(X))$, applying \eqref{eq:extra} at $2X$ gives
\begin{equation}\label{eq:add-one-sided}
 (R\setminus S)(X)=o(F(X))\quad\Longrightarrow\quad R(X)=o(F(X)).
\end{equation}
Taking $S=Q$ and $F(X)=\sqrt X$, we see that \eqref{eq:add-cond} for the squares implies the conjecture of Erd\H{o}s. We shall prove a multiplicative analogue of \eqref{eq:add-one-sided} in Section~\ref{sec:count}.

\subsection{A sharp bound for the symmetric difference}

There are two losses in \eqref{eq:extra}. We have only counted elements of $R$ up to $X/2$, and we may have counted the same element of $R\setminus S$ as many as $J$ times. We avoid both losses in the proof of the following theorem.

\begin{theorem}\label{thm:add-limit}
Let $S\subseteq\N$ be infinite and satisfy $K_S(X)^2=o(S(X))$. For every finite union $R\subseteq\N$ of nontrivial sumsets,
\[
 \limsup_{X\to\infty}\frac{(R\triangle S)(X)}{S(X)}\ge1.
\]
If in addition
\begin{equation}\label{eq:no-concentration}
 \lim_{\delta\downarrow0}\limsup_{X\to\infty}
 \frac{S(X)-S((1-\delta)X)}{S(X)}=0,
\end{equation}
then the same bound holds with $\liminf$ in place of $\limsup$.
\end{theorem}

\begin{proof}
Let $t\ge2$ be a fixed integer and put $\lambda=1-1/t$. We claim that
\begin{equation}\label{eq:companions}
 (R\triangle S)(X)\ge S(\lambda X)-o_t(S(X)).
\end{equation}
Indeed, it suffices to associate to all but $o_t(S(X))$ elements of $(R\cap S)_{\lambda X}$ distinct elements of $(R\setminus S)_X$. In proving \eqref{eq:companions} we may assume that $R(X)\le2S(X)$, since otherwise $(R\triangle S)(X)>S(X)$.

Write $R=\bigcup_{i=1}^J(A_i+B_i)$. We consider separately the sumsets for which one of the summands is finite and those for which both summands are infinite. Let $R_0$ denote the union of the former and $R_1$ the union of the latter.

We first consider $R_0$. For each sumset in the union defining $R_0$, choose a finite summand, say $A_i$, and let $D\ge1$ bound their diameters. All but $O_D(K_S(X))$ elements of $S_X$ are at distance greater than $2D$ from every other element of $S_X$, since each nonzero difference of absolute value at most $2D$ occurs at most $K_S(X)$ times.

For each such $s\in R_0\cap S_{\lambda X}$, write $s=a+b$ with $a\in A_i$, $b\in B_i$, and choose $a'\in A_i\setminus\{a\}$. Then $s'=a'+b\in R$ and $1\le |s'-s|\le D$. For large $X$, we have $s'\le\lambda X+D\le X$, so $s'\notin S$. Since the intervals $[s-D,s+D]$ are pairwise disjoint, distinct choices of $s$ give distinct values of $s'$ even if the sumsets overlap. Thus
\[
 (R_0\cap S)(\lambda X)\le (R\setminus S)(X)+O_D(K_S(X)).
\]

Next, we show that $(R_1\cap S)(\lambda X)=o_t(S(X))$. Let $A+B$ be one of the sumsets in the union defining $R_1$. Consider the $t-1$ sumsets
\[
 A_{jX/t}+B_{(t-j)X/t},\qquad 1\le j<t,
\]
Clearly, each of them is contained in $R_X$. We claim that their union contains $(A+B)_{\lambda X}$. Indeed, given $a+b\le\lambda X$, choose $j=\max(1,\lceil ta/X\rceil)$. Then $1\le j<t$ and $a\le jX/t\le a+X/t\le X-b$, as desired.

Suppose that for some $j$ and arbitrarily large $X$, the corresponding sumset contains $q\gg_t S(X)$ elements of $S$. Its size is at most $R(X)\le2S(X)\ll_t q$. Since $K_S(X)^2=o(q)$, it follows from Theorem~\ref{thm:finite} that one of the two summands has bounded size. This is impossible since $|A_{X/t}|$ and $|B_{X/t}|$ both tend to infinity. Thus each of the $t-1$ sumsets contains only $o_t(S(X))$ elements of $S$. Summing over $j$ and then over the finitely many sumsets defining $R_1$ proves the assertion.

Combining the two estimates, we obtain
\[
 S(\lambda X)\le (S\setminus R)(X)+(R_0\cap S)(\lambda X)+(R_1\cap S)(\lambda X)
 \le (R\triangle S)(X)+o_t(S(X)).
\]
This proves \eqref{eq:companions}. If \eqref{eq:no-concentration} holds, the assertion concerning the limit inferior follows upon dividing by $S(X)$, letting $X\to\infty$ and then letting $t\to\infty$.

To complete the proof, we observe that even without \eqref{eq:no-concentration}, there are arbitrarily large $X$ such that $S(\lambda X)\ge\lambda^2S(X)$. Otherwise, for a sufficiently large $X_0$, we would have $S(\lambda^{-j}X_0)>\lambda^{-2j}S(X_0)$ for each $j\ge1$, contradicting the trivial bound $S(X)\le X$. It follows from \eqref{eq:companions} that the limit superior is at least $\lambda^2$. Letting $t\to\infty$ finishes the proof.
\end{proof}

Condition \eqref{eq:no-concentration} holds whenever $S(\lambda X)/S(X)\to\lambda^\beta$ for each $\lambda>0$ and some $\beta\ge0$. It also holds for every infinite subset of the powers of two, since an interval $(X/2,X]$ contains at most one such power. For these sets $K_S(X)=1$, as $2^i-2^j$ with $i>j$ determines $j$ by its $2$-adic valuation and then determines $i$.

\subsection{Polynomial values}\label{sec:add-poly}

We shall use the following elementary observation to verify \eqref{eq:add-cond} for polynomial sequences. As usual, let $\tau(n)$ denote the number of positive divisors of $n$. Recall that $\tau(n)\ll_\eps n^\eps$ for each $\eps>0$.

\begin{lemma}\label{lem:poly-diff}
For $f\in\Z[x]$ of degree $d\ge2$ and $h\in\Z\setminus\{0\}$,
\[
 \#\{(u,v)\in\Z^2:f(u)-f(v)=h\}\le 2(d-1)\tau(|h|).
\]
\end{lemma}
\begin{proof}
For each solution $(u,v)$, the nonzero integer $r=u-v$ divides $h$. Thus there are at most $2\tau(|h|)$ choices for $r$. For each such choice, $f(v+r)-f(v)-h$ is a polynomial of degree $d-1$ in $v$, so there are at most $d-1$ choices for $v$.
\end{proof}

\begin{proof}[Proof of Theorem~\ref{thm:add-polynomial}]
Since $f$ is eventually increasing on the positive integers and $1\le f(x)\le X$ implies $|x|\ll_f X^{1/d}$, we have $S(X)\asymp_f X^{1/d}$. Choosing one preimage for each element of $S_X$ and applying Lemma~\ref{lem:poly-diff}, we obtain
\[
 K_S(X)\le 2(d-1)\max_{1\le h\le X}\tau(h)=X^{o(1)}.
\]
We first deduce the second assertion. Indeed, if $(R\cap S)(X)\gg X^\delta$ for some fixed $\delta>0$, then $R(X/2)\gg X^\delta$. Since $K_S(X)^2=o(X^\delta)$, it follows from \eqref{eq:extra} that $(R\setminus S)(X)\gg X^\delta$.

In view of Theorem~\ref{thm:add-limit}, it remains to verify \eqref{eq:no-concentration}. Let $0<\eta<1/2$. For sufficiently large $X$, if $(1-\eta)X<f(x)\le X$, then $|x|\asymp_f X^{1/d}$ and $|f'(x)|\gg_f X^{1-1/d}$. For each sign of $x$, the set of such real numbers $x$ is either empty or an interval of length $O_f(\eta X^{1/d})$ by the mean value theorem. Consequently,
\[
 S(X)-S((1-\eta)X)\ll_f \eta X^{1/d}+1.
\]
Dividing by $S(X)$ and letting $X\to\infty$ and then $\eta\to0$ gives \eqref{eq:no-concentration}, as required.

Finally, to see that \eqref{eq:add-sharp} is best possible, take $R=S+\{0,1\}$. By Lemma~\ref{lem:poly-diff} with $h=1$, $S$ and $S+1$ have at most $2(d-1)$ elements in common. Thus $(R\triangle S)(X)=S(X-1)+O_f(1)=S(X)+O_f(1)$.
\end{proof}

For a finite set $T=f(\{1,\ldots,N\})\cap\N$ we similarly have $|T|=N+O_f(1)$ and $K(T)=N^{o(1)}$. By Corollary~\ref{cor:cost}, the minimum of $|P\triangle T|$ over nontrivial sumsets $P$ is $N+o(N)$, and the minimum of $|P|$ subject to $T\subseteq P$ is $(2+o(1))N$. Section~\ref{sec:binomial} gives an analogous result for products.

\section{A counting criterion for product sets}\label{sec:count}

In this section, we give a sufficient condition for \eqref{eq:positive}, motivated by the proof in \cite{YipPerturb}. It suffices to consider a single nontrivial product set $P=AB$. Indeed, if $R=\bigcup_{i=1}^J P_i$, then $P_i\setminus S\subseteq R\setminus S$ for each $i$ and $R(X)\le\sum_{i=1}^J P_i(X)$.

To illustrate the idea, take $S=Q+1$ and suppose that $(P\setminus S)(X)=o(\sqrt X)$. Fix distinct $r,s\in A$. For each $b\in B$, either $rb$ or $sb$ belongs to $P\setminus S$, or both $rb-1$ and $sb-1$ are squares. The spacing argument in the introduction, with the implied constant now allowed to depend on $r/s$, gives only $O_{r,s}(\log(2X))$ such $b\le X$ in the latter case. This gives $B(X)=o(\sqrt X)$, and similarly $A(X)=o(\sqrt X)$.

These bounds alone do not imply $P(X)=o(\sqrt X)$. The key is to use the same estimate a second time, now allowing $r,s$ to vary in a dyadic interval. We can then apply Lemma~\ref{lem:graph} to count the pairs $(a,b)\in A\times B$ with $ab\le X$ and $ab\in S$.

For a general set $S$, write $E=P\setminus S$ and, for each finite nonempty $I\subseteq\N$, put
\[
 Q_S(I;T)=\#\{b\in\N:b\le T,\ rb\in S\text{ for every }r\in I\}.
\]
If $I=\{r_1,\ldots,r_h\}$, we also write $Q_S(r_1,\ldots,r_h;T)$ for $Q_S(I;T)$. In particular, $Q_S(a;T)$ is the number of multiples of $a$ in $S$ up to $aT$.

Throughout this section, we assume that $F$ is regularly varying of index $\beta>0$, eventually nondecreasing, and bounded above and away from zero on compact subintervals of $[1,\infty)$. If $F$ is given only for $X\ge3$, we set $F(X)=F(3)$ for $1\le X<3$. Since $F(2t)/F(t)\to2^\beta$, by iteration and monotonicity we have, for each $\eta>0$,
\begin{equation}\label{eq:rv}
 X^{\beta-\eta}\ll F(X)\ll X^{\beta+\eta},\qquad
 F(2t)\ge 2^{\beta/2}F(t)\quad\text{for all large }t.
\end{equation}

\subsection{Bounds for the counting functions}

Suppose that $E(T)=o(F(T))$. Fix distinct $r,s\in A$. For each $b\in B$, either at least one of $rb,sb$ belongs to $E$, or both belong to $S$. Thus
\begin{equation}\label{eq:factor}
 B(T)\le E(rT)+E(sT)+Q_S(r,s;T).
\end{equation}
Suppose that $Q_S(r,s;T)=o(F(T))$ for each fixed pair of distinct positive integers $r,s$. Since $E(rT)=o(F(rT))$ and $F(rT)\sim r^\beta F(T)$, it follows from \eqref{eq:factor} that $B(T)=o(F(T))$. By symmetry, we also have $A(T)=o(F(T))$.

To estimate $(P\cap S)(X)$, note that $ab\le X$ implies $\min(a,b)\le\sqrt X$. If $U\le\min(a,b)<2U$, then $\max(a,b)\le X/U$. In what follows, we take
\[
 U=1,2,4,\ldots,\qquad V=X/U.
\]
All sums over $U$ are over powers of two. We usually take $h=2$ and $Z=\sqrt X$ in the following lemma. For sums of two powers, we take $h=1$ and count multiples of a single integer. In Section~\ref{sec:distinct}, we take $Z<\sqrt X$ and treat the remaining products separately.

\begin{lemma}\label{lem:count-products}
Let $1\le Z=Z(X)\le\sqrt X$. Suppose that for some integer $h\ge1$ and function $\Psi\ge0$ we have
\begin{equation}\label{eq:pair}
 Q_S(I;V)\ll \Psi(U,V)
 \qquad (I\subseteq[U,2U),\ |I|=h,\ U\le Z)
\end{equation}
uniformly, and that
\begin{equation}\label{eq:sumcriterion}
 \sum_{U\le Z} F(U)F(V)^{1-1/h}\Psi(U,V)^{1/h}\ll F(X).
\end{equation}
If $A(T),B(T)=o(F(T))$, then
\[
 \#\{(a,b)\in A\times B:ab\le X,\ ab\in S,\ \min(a,b)\le Z\}=o(F(X)).
\]
If instead $A(T),B(T)=O(F(T))$, the number of pairs is $O(F(X))$.
\end{lemma}

\begin{proof}
By symmetry, it suffices to count the pairs with $a\le Z$. Fix $U\le Z$. Join $a\in A\cap[U,2U)$ to $b\in B\cap[1,V]$ if and only if $ab\in S$. Each pair under consideration with $U\le a<2U$ gives an edge. By \eqref{eq:pair}, any $h$ distinct vertices in the first class have $O(\Psi(U,V))$ common neighbors. Thus Lemma~\ref{lem:graph} bounds the number of edges by
\begin{equation}\label{eq:KST}
 (h-1)B(V)+O\bigl(A(2U)B(V)^{1-1/h}\Psi(U,V)^{1/h}\bigr).
\end{equation}
For $h=1$ this is simply the sum of the individual degree bounds $O(\Psi(U,V))$.

Suppose first that $A(T),B(T)=O(F(T))$. Since $V\ge\sqrt X$ and successive values of $V$ differ by a factor of two, it follows from \eqref{eq:rv} that $\sum_{U\le Z}F(V)\ll F(X)$. Also, $F(2U)\ll F(U)$. Summing \eqref{eq:KST} over $U\le Z$ and using \eqref{eq:sumcriterion} gives the desired bound $O(F(X))$.

Now suppose that $A(T),B(T)=o(F(T))$. Given $\eps>0$, choose $U_0$ such that $A(2U)\le\eps F(U)$ whenever $U\ge U_0$. For sufficiently large $X$, we also have $B(V)\le\eps F(V)$ for each $V\ge\sqrt X$. Thus the contribution from $U_0\le U\le Z$ is $O(\eps F(X))$ by the same argument. The number of remaining pairs is at most $A(2U_0)B(X)=o(F(X))$. Since $\eps$ is arbitrary, this completes the proof.
\end{proof}

In particular, to prove \eqref{eq:positive}, it suffices to show that $Q_S(r,s;T)=o(F(T))$ for each fixed pair $r\ne s$ and to verify \eqref{eq:pair} and \eqref{eq:sumcriterion} with $Z=\sqrt X$.

\subsection{Estimates for the dyadic sum}

For convenience, we summarize the choices of $h$ and $\Psi$ in our applications. In the first row, we sometimes consider the shifts separately or restrict the coefficients to a finite set. We explain how to do so in Section~\ref{sec:approx}. In the second row, $\sigma=1/k+1/\ell$ and $\eta>0$.
\[
\renewcommand{\arraystretch}{1.2}
\begin{array}{@{}lccc@{}}
 \hline
 \text{Set }S & \text{Theorems} & h & \Psi(U,V)\\
 \hline
 \text{Shifted powers and polynomial values} &\text{\ref{thm:shifts}, \ref{thm:dilations}, \ref{thm:polynomial}}&2& \log(2V)\\
 \text{Shifts of }x^k+y^\ell,\ k<\ell &\text{\ref{thm:mixed}}&1& V^\sigma U^{-\eta}\\
 \text{Shifted primes and almost primes} &\text{\ref{thm:primes}}&2& V(\log V)^{-2+o(1)}\\
 \hline
\end{array}
\]
Let us return to the example $S=Q+1$ and $F(X)=\sqrt X$. Taking $h=2$ and $\Psi(U,V)=\log(2V)$, we see that a typical summand in \eqref{eq:sumcriterion} is
\[
 U^{1/2}V^{1/4}\sqrt{\log(2V)}
 =\sqrt X\,V^{-1/4}\sqrt{\log(2V)}.
\]
Since $V\ge\sqrt X$, the sum over the $O(\log X)$ intervals is $O(X^{3/8}(\log X)^{3/2})$. We record the corresponding estimates for the three cases above.
\begin{samepage}
\begin{corollary}\label{cor:choices}
Condition \eqref{eq:sumcriterion} holds in each of the following cases.
\begin{enumerate}
 \item $\Psi(U,V)\ll(\log(2V))^C$ for a fixed $C\ge0$.
 \item $h=1$, $F(X)=X^\sigma$ and $\Psi(U,V)\ll V^\sigma U^{-\eta}$ for some $\sigma,\eta>0$.
 \item $F(X)=X(\log X)^{-\rho+o(1)}$ and $\Psi(U,V)\le V(\log V)^{-h\delta+o(1)}$ uniformly, where $\rho,\delta>0$ and
 \begin{equation}\label{eq:logcondition}
  \delta>\frac{\rho}{h}+\max\{1-\rho,0\}.
 \end{equation}
\end{enumerate}
\end{corollary}
\end{samepage}

\begin{proof}
In (1), $U,V\le X$ and $UV=X$. By \eqref{eq:rv} each summand is at most $X^{\beta+o(1)}V^{-\beta/h}\le X^{\beta-\beta/(2h)+o(1)}$. There are $O(\log X)$ summands. In (2) the sum is at most a constant times $X^\sigma\sum_{i\ge0}2^{-i\eta}$.

In (3) put $U=2^i$. Since $\log V\asymp\log X$ and $\log(2U)\asymp i+1$, the sum in \eqref{eq:sumcriterion} divided by $F(X)$ is at most
\[
 (\log X)^{\rho/h-\delta+o(1)}
       \sum_{2^i\le\sqrt X}(i+1)^{-\rho}
 \ll(\log X)^{\rho/h-\delta+\max\{1-\rho,0\}+o(1)}.
\]
Here the $o(1)$ in the exponent absorbs a factor $\log\log X$ when $\rho=1$. The final exponent is negative by \eqref{eq:logcondition}.
\end{proof}

For example, for shifted almost primes, we take $h=2$, $\delta=1$ and $\rho=\gamma$. Then \eqref{eq:logcondition} holds whenever $1\le\gamma<2$. When $\gamma=2$, we need to keep track of the powers of $\log\log X$ in the sieve estimate (see Section~\ref{sec:primes}).

It is worth pointing out why this argument alone does not suffice to prove Theorem~\ref{thm:app-prescribed}. For integers with restricted prime factors, the sieve gives $\delta=\rho=1-\tau$. In this case \eqref{eq:logcondition} reduces to $\rho(2-1/h)>1$, which fails for every $h$ when $\rho\le1/2$. In Section~\ref{sec:distinct}, we shall see how to overcome this difficulty by counting distinct products.

\subsection{Finite unions and approximation}\label{sec:approx}

Suppose that $S=S_1\cup S_2$ and that we have good upper bounds on $Q_{S_1}(r,s;T)$ and $Q_{S_2}(r,s;T)$. In general, we cannot deduce a similar bound on $Q_S(r,s;T)$, since we may have $rb\in S_1$ and $sb\in S_2$. However, if $A$ has at least three elements, we can simply fix three distinct elements of $A$ in the argument leading to \eqref{eq:factor}. By the pigeonhole principle, if all three products belong to $S$, then two of them belong to the same $S_j$.

The following proposition is a generalization of this observation. We also allow $S$ to be approximated by a union of $m$ sets. This will enable us to deal with the infinitely many coefficients in Theorem~\ref{thm:dilations}. In our applications, we take $r=h=2$.

\begin{proposition}\label{lem:count}
Fix integers $m\ge1$, $r\ge2$. For each $\eps>0$ let $S_\eps=\bigcup_{j=1}^m S_j\subseteq S$ satisfy
\begin{equation}\label{eq:approx}
 \limsup_{X\to\infty}\frac{(S\setminus S_\eps)(X)}{F(X)}\le\eps.
\end{equation}
Suppose each $S_j$ satisfies both of the following conditions.
\begin{enumerate}
\item[\rm(i)] For every fixed $r$-element subset $I$ of $\N$, we have $Q_{S_j}(I;T)=o(F(T))$.
\item[\rm(ii)] The bounds \eqref{eq:pair} and \eqref{eq:sumcriterion} hold for $S_j$ with $Z=\sqrt X$ and some $h\ge1$.
\end{enumerate}
The sets $S_j$ and estimates may depend on $\eps$. If $P=AB$ and $\min(|A|,|B|)>m(r-1)$, then
\[
 (P\setminus S)(X)=o(F(X))\quad\Longrightarrow\quad P(X)=o(F(X)).
\]
\end{proposition}

\begin{proof}
Suppose that $(P\setminus S)(X)=o(F(X))$. Fix a subset $A_0$ of $A$ of size $m(r-1)+1$. For each $\eps>0$, let $E_\eps=P\setminus S_\eps$. Given $b\in B$, either $ab\in E_\eps$ for some $a\in A_0$, or at least $r$ of the products $ab$ with $a\in A_0$ belong to the same $S_j$. Consequently,
\[
 B(T)\le\sum_{a\in A_0} E_\eps(aT)
 +\sum_{j=1}^m\ \sum_{\substack{I\subseteq A_0\\|I|=r}}Q_{S_j}(I;T).
\]
By (i) the double sum is $o(F(T))$ for fixed $\eps$. Since $E_\eps\subseteq(P\setminus S)\cup(S\setminus S_\eps)$, \eqref{eq:approx} and regular variation give
\[
 \limsup_{T\to\infty}\frac{B(T)}{F(T)}\le\eps\sum_{a\in A_0}a^\beta.
\]
Since $A_0$ was chosen independently of $\eps$, we can let $\eps\to0$ to obtain $B(T)=o(F(T))$. Similarly, $A(T)=o(F(T))$.

Now fix $\eps>0$. By (ii) and Lemma~\ref{lem:count-products}, we have $(P\cap S_j)(X)=o(F(X))$ for each $1\le j\le m$. Thus $P(X)\le E_\eps(X)+o(F(X))$, and it follows from \eqref{eq:approx} that $\limsup_{X\to\infty}P(X)/F(X)\le\eps$. Letting $\eps\to0$ proves the proposition.
\end{proof}

\section{Shifted powers and polynomial value sets}\label{sec:shifts}

We now prove Theorems~\ref{thm:shifts}, \ref{thm:dilations} and~\ref{thm:polynomial}. Recall that $AB\subseteq\M_{k,n}$ if and only if $ab-n$ is a positive $k$-th power for each $a\in A$ and $b\in B$. When $|A|,|B|\ge2$, such a pair $(A,B)$ is called a bipartite Diophantine tuple with property $BD_k(-n)$ \cite{YipBipartite}. For related results on Diophantine tuples and shifted products, see \cite{Gyarmati,GSS,GS} and \cite{BHP,BD,BG,Dujella}.

For $k\ge3$, the argument in \cite{YipPerturb} uses bounds on the sizes of such tuples under suitable restrictions on the elements of $A$ and $B$. By Section~\ref{sec:count}, it suffices to take $A=\{r,s\}$ with $r,s$ of comparable size and bound $B(T)$ in terms of $T$. The observation in the introduction on the spacing of rational numbers allows us to do so for all $k\ge2$.

\subsection{Spacing of rational numbers}

Two distinct fractions $u/v$ and $u'/v'$ with integer numerators and positive denominators at most $V$ differ by at least $1/(vv')\ge 1/V^2$. Thus, for any interval $I$ of length $\Delta$,
\begin{equation}\label{eq:fraction-count}
 \#\{u/v\in I:u\in\Z,\ v\in\N,\ v\le V\}\le 1+\Delta V^2.
\end{equation}

\begin{lemma}\label{lem:spacing}
Let $p,q\in\Q[z]$ be polynomials of degree $d\ge2$ with positive leading coefficients. Suppose that the coefficient of $z^{d-1}$ in each polynomial is zero. Fix $K>1$. If $r,s$ are distinct positive integers with $\max(r,s)\le K\min(r,s)$, then all but $O_{p,q,K}(\log(2T))$ solutions to
\[
 p(u)=rb,\qquad q(v)=sb,\qquad b\le T,\qquad b,u,v\in\N
\]
satisfy the polynomial identity
\begin{equation}\label{eq:identity}
 sp(\lambda z)\equiv rq(z),\qquad \lambda=u/v.
\end{equation}
\end{lemma}

\begin{proof}
Write $p(z)=a_pz^d+O_p(z^{d-2})$ and $q(z)=a_qz^d+O_q(z^{d-2})$. We may assume that $u$ and $v$ are sufficiently large in terms of $p,q$, at the cost of $O_{p,q}(1)$ solutions. Indeed, fixing either variable determines $b$ and leaves at most $d$ choices for the other.

Fix $Y\ge1$ and consider the solutions with $Y\le b<2Y$. Put $W=(\max(r,s)Y)^{1/d}$. Since $1/K\le r/s\le K$, we have $u,v\asymp_{p,q,K}W$. Comparing leading terms, we obtain
\[
 \frac{a_p u^d}{a_q v^d}=\frac rs\bigl(1+O_{p,q,K}(W^{-2})\bigr),
 \qquad
 \frac uv=\left(\frac{ra_q}{sa_p}\right)^{1/d}+O_{p,q,K}(W^{-2}).
\]
The assumption on the coefficients of $z^{d-1}$ is crucial for the error term $O_{p,q,K}(W^{-2})$. Since $v\ll_{p,q,K}W$, it follows from \eqref{eq:fraction-count} that there are only $O_{p,q,K}(1)$ choices for $\lambda=u/v$.

For each such $\lambda$, we have $sp(\lambda v)=rq(v)$. Unless \eqref{eq:identity} holds, this gives at most $d$ choices for $v$, each determining $u$ and $b$. Summing over the $O(\log(2T))$ dyadic intervals finishes the proof.
\end{proof}

Let $\mathcal F\subseteq\Q[z]$ be a finite family of polynomials of the same degree $d\ge2$, each with positive leading coefficient and zero coefficient of $z^{d-1}$. Suppose that \eqref{eq:identity} is impossible for all $p,q\in\mathcal F$ (possibly equal), distinct $r,s\in\N$ and $\lambda\in\Q_{>0}$. If all but finitely many elements of $S'\subseteq\N$ lie in $\bigcup_{p\in\mathcal F}p(\N)$, then for each fixed $K>1$,
\begin{equation}\label{eq:common}
 Q_{S'}(r,s;T)\ll_{\mathcal F,K,S'}\log(2T)
 \qquad(r\ne s,\ \max(r,s)\le K\min(r,s)).
\end{equation}
Indeed, we sum the estimate in Lemma~\ref{lem:spacing} over $p,q\in\mathcal F$, noting that each exceptional element of $S'$ gives at most two additional choices of $b$.

Thus $S'$ satisfies both assumptions of Proposition~\ref{lem:count} with $r=h=2$ for any $F$ as in Section~\ref{sec:count}. For (i), we take $K$ sufficiently large for the given pair and use $\log(2T)=o(F(T))$. For (ii), we take $K=2$ and apply Corollary~\ref{cor:choices}(1).

\subsection{Finite unions of shifted powers}

For $p(z)=z^k+n$ and $q(z)=z^k+m$, comparing the leading coefficients and the constant terms shows that \eqref{eq:identity} is equivalent to
\begin{equation}\label{eq:resonance}
 \lambda^k=r/s=n/m\qquad(n,m\ne0).
\end{equation}
Thus we obtain the following characterization of the sets of shifts for which \eqref{eq:positive} holds with $F(X)=X^{1/k}$.

\begin{theorem}\label{thm:nonres}
Let $k\ge2$ and let $H\subseteq\Z\setminus\{0\}$ be finite and nonempty. Suppose $n/m\notin(\Q_{>0})^k$ for all distinct $n,m\in H$. Let $F$ be regularly varying with positive index, as in Section~\ref{sec:count}. For every finite union $R$ of nontrivial product sets,
\[
 (R\setminus \M_{k,H})(X)=o(F(X))\quad\Longrightarrow\quad R(X)=o(F(X)).
\]
In particular, no $o(F(X))$ perturbation of any $S\subseteq\M_{k,H}$ with $S(X)\sim F(X)$ is such a union.

If two distinct shifts in $H$ have ratio in $(\Q_{>0})^k$, then $\M_{k,H}$ contains a nontrivial product set with $\gg X^{1/k}$ elements up to $X$. Thus the implication fails for $F(X)=X^{1/k}$ in this case.
\end{theorem}

\begin{proof}
By \eqref{eq:resonance}, the assumption on the shifts rules out \eqref{eq:identity} for $r\ne s$. Hence \eqref{eq:common} holds for $\M_{k,H}$. The first assertion follows from Proposition~\ref{lem:count} with $m=1$ and $S_\eps=\M_{k,H}$. For the second assertion, see the discussion following \eqref{eq:positive}.

Conversely, if the ratio of two distinct shifts is $(p/q)^k$ with $p,q\in\N$ relatively prime, then these shifts are $dp^k,dq^k$ for some nonzero integer $d$. Consequently,
\[
 \{p^k,q^k\}\M_{k,d}\subseteq\M_{k,H}.
\]
For fixed $p$, the subset $p^k\M_{k,d}$ alone has $(1/p+o(1))X^{1/k}$ elements up to $X$, as required.
\end{proof}

Taking $H=\{1\}$ proves the conjecture of Hajdu and S\'ark\"ozy for all $k\ge2$. To treat arbitrary $H$, we examine the preceding example more closely. We show that under the assumptions below, one factor must be a finite set of $k$-th powers multiplied by a common integer.

Fix $k\ge2$ and finite nonempty $H\subseteq\Z\setminus\{0\}$, and write
\[
 h=|H|,\qquad H_0=\max_{n\in H}|n|,\qquad \alpha=1/k,\qquad M=\M_{k,H}.
\]
Since the gaps between consecutive $k$-th powers tend to infinity, each sufficiently large element of $M$ belongs to exactly one of the sets $\M_{k,n}$ with $n\in H$.

\begin{proposition}\label{prop:structure}
Suppose $P=AB$ is a nontrivial product set satisfying
\[
 (P\setminus M)(X)=o(X^\alpha),\qquad
 \limsup_{X\to\infty}\frac{(P\cap M)(X)}{X^\alpha}>0.
\]
Then $h\ge2$, and after interchanging the factors if necessary,
\[
 2\le |A|\le h,\qquad A=\{gc^k:c\in C\},
\]
where $g=\gcd A$ and $C\subseteq\N$ is a finite set with $\gcd C=1$. Moreover,
\[
 D_C=\{d\in\Z\setminus\{0\}:dc^k\in H\ \text{for all }c\in C\}\ne\varnothing,
\]
and all but $o(X^\alpha)$ elements $b\in B\cap[1,X]$ satisfy
\begin{equation}\label{eq:normal}
 gb=z^k+d\qquad\text{for some }z\in\N,\ d\in D_C.
\end{equation}
If $n_*\in H$ satisfies $|n_*|=H_0$ and $c_*=\max C$, then all but $o(X^\alpha)$ elements $t^k+n_*\le X$ of $P\cap\M_{k,n_*}$ satisfy both $c_*\mid t$ and $c_*^k\mid n_*$.
\end{proposition}

\begin{proof}
We first show that $\min(|A|,|B|)\le h$. Indeed, for each $n\in H$, taking $m=n$ in \eqref{eq:resonance} forces $r=s$. Thus \eqref{eq:common} holds for each $\M_{k,n}$ separately. If $|A|,|B|>h$, then applying Proposition~\ref{lem:count} to the union of these $h$ sets with $r=2$ and $F(X)=X^\alpha$ gives $P(X)=o(X^\alpha)$, contrary to our assumption. Without loss of generality, we may therefore assume that $2\le|A|\le h$.

Fix $a_0\in A$. Since $A$ is finite, for all but $o(T^\alpha)$ elements $b\in B\cap[1,T]$, we have unique representations
\[
 ab=x_a^k+\nu_a,\qquad x_a\in\N,\quad \nu_a\in H\qquad(a\in A).
\]
Indeed, at most $\sum_{a\in A}(P\setminus M)(aT)=o(T^\alpha)$ choices of $b$ give a product outside $M$, and only finitely many products have two representations as shifted powers.

For each $a\in A\setminus\{a_0\}$, we compare the representations of $ab$ and $a_0b$. Applying Lemma~\ref{lem:spacing} and \eqref{eq:resonance} to each of the finitely many choices of $a,\nu_a,\nu_{a_0}$, we obtain, with at most $O_{k,H,A}(\log(2T))$ further exceptions,
\[
 \frac{x_a^k}{a}=\frac{x_{a_0}^k}{a_0},\qquad
 \frac{\nu_a}{a}=\frac{\nu_{a_0}}{a_0}\qquad(a\in A).
\]
Let $B_0$ consist of the $b$ satisfying these conditions. Then $(B\setminus B_0)(T)=o(T^\alpha)$. Since $P(T)\le |A|B(T)$ and $\limsup_{T\to\infty} P(T)/T^\alpha>0$, we have $B_0\ne\varnothing$.

Let $b\in B_0$ and put $z=\gcd_{a\in A}x_a$. The two vectors $(x_a^k)_{a\in A}$ and $(a)_{a\in A}$ are proportional. Dividing each by the greatest common divisor of its entries, we obtain the same vector. In other words,
\[
 (x_a/z)^k=a/g,\qquad g=\gcd A.
\]
In particular, the positive integer $c_a=x_a/z$ is independent of the choice of $b\in B_0$. Letting $C=\{c_a:a\in A\}$, we have $\gcd C=1$ and $A=\{gc^k:c\in C\}$. Substituting $a=gc_a^k$ and $x_a=c_az$ into $ab=x_a^k+\nu_a$, we obtain
\[
 \nu_a=c_a^k(gb-z^k)\qquad(a\in A),
\]
so $d=gb-z^k$ lies in $D_C$. This proves \eqref{eq:normal}.

Finally, suppose that $b\in B_0$ and $(gc^k)b=t^k+n_*$ for some $c\in C$. By \eqref{eq:normal}, we also have $(gc^k)b=(cz)^k+dc^k$ with $d\in D_C$. By the uniqueness of the representation, $t=cz$ and $n_*=dc^k$. It follows that
\[
 H_0=|n_*|=|d|c^k\le |d|c_*^k\le H_0
\]
since $dc_*^k\in H$. Thus $c=c_*$, so $c_*\mid t$ and $c_*^k\mid n_*$. Since $A$ is finite, the remaining elements $b\in B\setminus B_0$ give rise to only $o(X^\alpha)$ products up to $X$, as desired.
\end{proof}

\begin{corollary}\label{cor:maxshift}
Let $n_*\in H$ satisfy $|n_*|=H_0$. If $P=AB$ is nontrivial and $(P\setminus M)(X)=o(X^\alpha)$, then
\begin{equation}\label{eq:half}
 (P\cap\M_{k,n_*})(X)\le (1/2+o(1))X^\alpha.
\end{equation}
The constant $1/2$ is best possible for arbitrary finite sets of nonzero shifts. Moreover, for
\[
 Q_H=\{t^k+n_*:t\in\N,\ \gcd(t,H_0)=1\}\cap\N,
\]
we have $(P\cap Q_H)(X)=o(X^\alpha)$.
\end{corollary}

\begin{proof}
If $(P\cap M)(X)=o(X^\alpha)$, both assertions are immediate. Otherwise Proposition~\ref{prop:structure} applies with $c_*\ge2$. All but $o(X^\alpha)$ elements $t^k+n_*\le X$ of $P\cap\M_{k,n_*}$ have $c_*\mid t$, giving \eqref{eq:half}. Furthermore, for such an element we must have $c_*^k\mid n_*$, so $t$ and $H_0$ have a common prime divisor. This proves the assertion about $Q_H$.

For sharpness, take $H=\{n,2^kn\}$ and $P=\{1,2^k\}\M_{k,n}$ with $n\ne0$. Then $P\subseteq M$ and $P\cap\M_{k,2^kn}$ contains $t^k+2^kn$ for all sufficiently large even $t$, giving equality asymptotically in \eqref{eq:half}.
\end{proof}

We are now ready to prove Theorem~\ref{thm:shifts}. The point of the second assertion of Corollary~\ref{cor:maxshift} is that $Q_H$ is independent of the product set $P$.

\begin{proof}[Proof of Theorem~\ref{thm:shifts}]
Fix $n_*\in H$ of maximal absolute value and take $Q_H$ as in Corollary~\ref{cor:maxshift}. Writing $\varphi$ for Euler's totient function and counting $t$ in the reduced residue classes modulo $H_0$, we obtain
\[
 Q_H(X)=\frac{\varphi(H_0)}{H_0}X^\alpha+O_{k,H}(1).
\]
Suppose, for the sake of contradiction, that an $o(X^\alpha)$ perturbation $R$ of $M$ can be written as $R=\bigcup_{i=1}^J P_i$, where each $P_i$ is a nontrivial product set. Then $(P_i\setminus M)(X)=o(X^\alpha)$ for each $i$. By Corollary~\ref{cor:maxshift}, we have $(R\cap Q_H)(X)\le\sum_{i=1}^J(P_i\cap Q_H)(X)=o(X^\alpha)$. On the other hand, $(Q_H\setminus R)(X)\le(M\setminus R)(X)=o(X^\alpha)$, contradicting the above estimate for $Q_H(X)$.
\end{proof}

In fact, the above argument only requires $(R\setminus M)(X)=o(X^\alpha)$ and $\limsup_{X\to\infty}(R\cap Q_H)(X)/X^\alpha>0$.

We remark that the assumption that $F$ has positive index in Theorem~\ref{thm:nonres} cannot be dropped. To see this, we return to the Pell equation in the introduction. Let $\lambda=3+2\sqrt2$ and write $\lambda^j=y_j+x_j\sqrt2$ with $x_j,y_j\in\N$ for each $j\ge1$. Since $y_j^2-2x_j^2=1$, we have $2(x_j^2+1)=y_j^2+1$. Thus
\[
 P=\{1,2\}\{x_j^2+1:j\ge1\}\subseteq\M_{2,1}.
\]
Each $x_j$ is even by the binomial theorem, so the two sequences are disjoint. Since $x_j=(\lambda^j-\lambda^{-j})/(2\sqrt2)$, each contributes $(\log X)/(2\log\lambda)+O(1)$ terms up to $X$. Hence $P$ is a nontrivial product set with $P(X)\sim\log X/\log\lambda$, so \eqref{eq:positive} fails for $S=\M_{2,1}$ and $F(X)=\log(2X)$.

\subsection{Shifted powers with varying coefficients}\label{sec:dilations}

In Theorem~\ref{thm:dilations}, we fix the shift $n\ne0$ and allow the leading coefficient to vary. As we shall see, the constant terms alone rule out the identity \eqref{eq:identity}.

\begin{proof}[Proof of Theorem~\ref{thm:dilations}]
Put $\alpha=1/k$ and $F(X)=X^\alpha$. Given $\eps>0$, choose a finite nonempty $C_0\subseteq C$ with $\sum_{c\in C\setminus C_0}c^{-\alpha}\le\eps$. Set
\[
 S_\eps=\{cx^k+n:c\in C_0,\ x\in\N\}\cap\N.
\]
For each coefficient $c\in C\setminus C_0$, there are at most $((X+|n|)/c)^\alpha$ possible positive integers $x$ with $cx^k+n\le X$. Summing over these coefficients gives
\[
 (S\setminus S_\eps)(X)\le (X+|n|)^\alpha\sum_{c\in C\setminus C_0}c^{-\alpha},
\]
so \eqref{eq:approx} holds with $m=1$. Now let $p(z)=cz^k+n$ and $q(z)=c'z^k+n$ with $c,c'\in C_0$. As observed above, \eqref{eq:identity} would imply $sn=rn$, which is impossible for $r\ne s$. Hence \eqref{eq:common} holds for $S_\eps$. The desired implication now follows from Proposition~\ref{lem:count}.

For the last assertion, each fixed $c_0\in C$ gives $c_0^{-\alpha}X^\alpha+O(1)$ distinct elements of $S$ up to $X$. Hence the counting function of any $o(X^\alpha)$ perturbation is $\gg X^\alpha$.
\end{proof}

\begin{proof}[Proof of Corollary~\ref{cor:monomial}]
Let $q=\min_i k_i$. The product of the variables with exponent $q$ ranges over $\N$, since all but one may be set equal to $1$. The remaining variables give the coefficients
\[
 C=\left\{\prod_{k_i>q}y_i^{k_i}:y_i\in\N\right\},\qquad
 \sum_{c\in C}c^{-1/q}\le\prod_{k_i>q}\sum_{y\ge1}y^{-k_i/q}<\infty.
\]
Here an empty product is $1$. The result follows from Theorem~\ref{thm:dilations}.
\end{proof}

When $k=1$ and $\sum_{c\in C}1/c<\infty$, the same estimate for the omitted values holds, but \eqref{eq:common} fails for a single arithmetic progression. Indeed, $b\in 1+c\N$ implies $(1+c)b\in1+c\N$. Section~\ref{sec:one-variable} treats progressions whose common differences are absolute values of a polynomial.

\subsection{Values of a polynomial in one variable}\label{sec:polynomial}

For a quadratic polynomial, we can complete the square and compare the constant terms as in the proof of Theorem~\ref{thm:dilations}, provided the discriminant is nonzero. In general, we first eliminate the term of degree $d-1$. Any remaining nonzero term of degree less than $d$ will then play the role of the constant term.

\begin{proof}[Proof of Theorem~\ref{thm:polynomial}]
Write $f(x)=a_dx^d+a_{d-1}x^{d-1}+\cdots$, with $a_d>0$. Make an affine change of variable by setting
\[
 g(z)=f\left(\frac{z-a_{d-1}}{da_d}\right).
\]
Then $g\in\Q[z]$ and the coefficient of $z^{d-1}$ in $g$ is zero. Moreover, $f(x)=g(da_dx+a_{d-1})$ for each $x\in\Z$. We claim that $g$ is not a monomial. Otherwise, writing $a_{d-1}/(da_d)=c/b$ in lowest terms with $b>0$, we would have $f(x)=\lambda(bx+c)^d$ with $\lambda\in\Q_{>0}$. Since $(bx+c)^d$ is primitive and $f\in\Z[x]$, Gauss's lemma implies that $\lambda\in\Z$, contradicting \eqref{eq:exceptional}.

Take $\mathcal F=\{g(z)\}$ for odd $d$ and $\mathcal F=\{g(z),g(-z)\}$ for even $d$. The union of the sets $p(\N)$ for $p\in\mathcal F$ contains all but finitely many elements of $V_f$, since for odd $d$ we have $g(z)<0$ for all sufficiently large negative $z$. We may ignore the congruence $z\equiv a_{d-1}\pmod{da_d}$ as we only need an upper bound.

Choose $j<d$ such that the coefficient of $z^j$ in $g$ is nonzero. For any two of these polynomials the corresponding coefficients have the same absolute value, as do the leading coefficients. Thus comparing terms of degrees $d$ and $j$ in \eqref{eq:identity} and taking absolute values gives
\[
 \lambda^d=r/s=\lambda^j.
\]
Since $\lambda>0$ and $j<d$, we have $\lambda=1$ and hence $r=s$. Thus \eqref{eq:common} holds for $V_f$. Proposition~\ref{lem:count} with $m=1$ gives \eqref{eq:positive} for $S=V_f$ and every $F$ satisfying the hypotheses of Section~\ref{sec:count}. Taking $F(X)=X^{1/d}$ proves the first assertion. The second follows since $V_f(X)\asymp_f X^{1/d}$, as in the proof of Theorem~\ref{thm:add-polynomial}.
\end{proof}

\subsection{A finite analogue for shifted powers}\label{sec:binomial}

How large must a nontrivial product set be if it contains the first $N$ shifted $k$-th powers? To apply Corollary~\ref{cor:cost} in $\Q_{>0}$, we need to bound the number of representations of each quotient $(x^k+n)/(y^k+n)=b/a\ne1$. In lowest terms, $a$ and $b$ are both $O_{k,n}(N^k)$ but need not be comparable. The following estimate will also be useful in Section~\ref{sec:mixed}.

\begin{lemma}\label{lem:binomial}
Fix an integer $j\ge2$ and a real number $C>0$. Let $Z\ge2$, let $a,b$ be coprime positive integers and let $h$ be a nonzero integer. If $\max(a,b,|h|)\le Z^C$, then for every $\eps>0$,
\[
 \#\{(u,v)\in\Z^2:0\le u,v\le Z,\ au^j-bv^j=h\}
 \ll_{j,C,\eps} Z^\eps.
\]
\end{lemma}

\begin{proof}
Let $R$ denote the number of solutions. Those with $uv=0$ contribute $O(1)$. For $j=2$, write $(au)^2-abv^2=ah$. If $ab$ is not a square, the result follows from Cilleruelo and Garaev \cite[Lemma~4]{CG}, since $au,v,ab$ and $|ah|$ are bounded by fixed powers of $Z$. If $ab=s^2$, use the factorization $(au-sv)(au+sv)=ah$ and the divisor bound.

Suppose that $j\ge3$. For each solution put $g=\gcd(u,v)$. Then $g^j\mid h$ and $(u/g,v/g)$ is a primitive solution of
\[
 aX^j-bY^j=h/g^j.
\]
The binary form on the left has content one and nonzero discriminant. By Stewart \cite[Theorem~1, pp.~795--796]{Stewart}, the number of primitive solutions for each $g$ is $O_j(j^{\omega(|h|/g^j)})$, where $\omega(m)$ counts the distinct prime divisors of $m$. Summing over $g$ and using $2^{\omega(m)}\le\tau(m)$ and the divisor bound, we obtain
\[
 R\ll_j\tau(|h|)j^{\omega(|h|)}\ll_{j,C,\eps} Z^\eps.\qedhere
\]
\end{proof}

For a finite set $T\subseteq\Q_{>0}$, define the multiplicative analogue of $K(T)$ by
\[
 K_\times(T)=\max\bigl(\{1\}\cup
 \{|\{(u,v)\in T^2:u/v=\lambda\}|:\lambda\in\Q_{>0},\ \lambda\ne1\}\bigr).
\]

\begin{corollary}\label{cor:finite-products}
For fixed $k\ge2$ and $n\ne0$, let $T_N=\{x^k+n:1\le x\le N\}\cap\N$. Then $K_\times(T_N)=N^{o(1)}$. Among finite nontrivial product sets $P\subseteq\N$, the minimum of $|P\triangle T_N|$ is $N+o(N)$, and the minimum of $|P|$ subject to $T_N\subseteq P$ is $(2+o(1))N$. If $T_N\subseteq P=AB$ with $|A|,|B|\ge2$ and $|P|=(2+o(1))N$, then $\min(|A|,|B|)=2$ for all sufficiently large $N$.
\end{corollary}

\begin{proof}
Write a quotient of distinct elements of $T_N$ as $b/a$ in lowest terms. Each representation gives a solution of $ax^k-by^k=n(b-a)$ with $1\le x,y\le N$. The right-hand side is nonzero and has absolute value $O_{k,n}(N^k)$. Thus Lemma~\ref{lem:binomial} with $Z=N$ and $C=k+1$ gives $K_\times(T_N)=N^{o(1)}$.

As $|T_N|=N+O_n(1)$, Corollary~\ref{cor:cost} in $\Q_{>0}$ gives both lower bounds and the assertion about $\min(|A|,|B|)$. The product set $\{1,2\}T_N$ gives both upper bounds.
\end{proof}

We point out that this corollary is consistent with the example $\{1,q\}S$ in the introduction. Indeed, let $T=\M_{k,n}\cap[1,X]$ and fix $q\ge2$. Since $|T\cap qT|\le K_\times(T)=X^{o(1)}$, the product set $\{1,q\}T$ has $(2+o(1))|T|$ elements. However, only $T(X/q)=(q^{-1/k}+o(1))|T|$ elements of $qT$ lie in the interval $[1,X]$.

\section{Shifts of sums of two powers}\label{sec:mixed}

In this section, we prove Theorem~\ref{thm:mixed}. Let $2\le k<\ell$ be integers and let $n$ be a nonzero integer. As in the statement of the theorem, let $S$ be the set of positive integers of the form $x^k+y^\ell+n$ with $x,y\in\Z_{\ge0}$. For convenience, write
\[
 \alpha=1/k,\qquad \beta=1/\ell,\qquad \sigma=\alpha+\beta.
\]
The reason for assuming $k<\ell$ is easy to see. Given two representations of the same integer up to $X$, say $x^k+y^\ell+n=u^k+v^\ell+n$, there are only $O(X^{2\beta})=o(X^\sigma)$ choices for the pair $(y,v)$. Once $y\ne v$ are fixed, the number of choices for $(x,u)$ is small by Lemma~\ref{lem:poly-diff}. We shall use a similar argument to estimate $Q_S(r,s;T)$. Throughout the section, the implied constants may depend on $k,\ell$ and $n$.

\subsection{Representations and distinct values}\label{sec:equal-values}

To treat both questions simultaneously, consider the equations
\[
 rb=x^k+y^\ell+n,\qquad sb=u^k+v^\ell+n
\]
with fixed $r,s\in\N$, $1\le b\le T$ and $x,y,u,v\in\Z_{\ge0}$. Eliminating $b$ gives
\begin{equation}\label{eq:mixed-pair}
 sx^k-ru^k=rv^\ell-sy^\ell+n(r-s).
\end{equation}
There are $O_{r,s}(T^{2\beta})$ choices for $(y,v)$. Whenever the right-hand side of \eqref{eq:mixed-pair} is nonzero, there are at most $T^{o(1)}$ choices for $(x,u)$. Indeed, divide \eqref{eq:mixed-pair} by $\gcd(r,s)$ and apply Lemma~\ref{lem:binomial} with $Z=T$ and $C=2$. This is valid for all sufficiently large $T$, since $r,s$ are fixed, $x,u\ll_{r,s}T^\alpha$ and the right-hand side is $O_{r,s}(T)$.

We first deduce the asymptotic formula for $S(X)$. Take $r=s=1$ and $T=X$. If the right-hand side of \eqref{eq:mixed-pair} is zero, then $y=v$ and hence $x=u$. Thus there are at most $X^{2\beta+o(1)}=o(X^\sigma)$ ordered pairs of distinct representations of the same positive integer up to $X$. Since an integer with $j\ge1$ representations contributes $j(j-1)\ge j-1$ such pairs, it suffices to count the representations. Putting $Y=X-n$, we see that the number of pairs $(x,y)$ with $1\le x^k+y^\ell+n\le X$ is
\[
 \sum_{0\le y\le Y^\beta}(Y-y^\ell)^\alpha+O(Y^\beta+1)
 \sim Y^\sigma\int_0^1(1-t^\ell)^\alpha\,dt
 \sim c_{k,\ell}X^\sigma
\]
by a Riemann sum approximation. Here the error term accounts for the integer parts and the bounded number of pairs for which $x^k+y^\ell+n\le0$.

Next, suppose that $r\ne s$. If the right-hand side of \eqref{eq:mixed-pair} vanishes, then $rv^\ell-sy^\ell=n(s-r)\ne0$. Dividing by $\gcd(r,s)$ and applying Lemma~\ref{lem:binomial} with exponent $\ell$ as above, we obtain at most $T^{o(1)}$ such pairs $(y,v)$. For each of them, there are $O_{r,s}(T^\alpha)$ choices for $x$, and $x$ uniquely determines $u$. Combining the two cases, we obtain
\begin{equation}\label{eq:mixed-fixed}
 Q_S(r,s;T)\ll_{r,s}T^{2\beta+o(1)}+T^{\alpha+o(1)}=o(T^\sigma).
\end{equation}
\subsection{Counting multiples}

The estimate \eqref{eq:mixed-fixed} suffices for \eqref{eq:factor}, but the implied constant depends on $r$ and $s$. To apply Lemma~\ref{lem:count-products}, we take $h=1$ and estimate $Q_S(a;T)$ uniformly in $a$. Observe that if $a\mid x^k+y^\ell+n$, then $x^k\equiv-y^\ell-n\pmod a$. When $\gcd(a,y^\ell+n)$ is large, this congruence may have many solutions in $x$. The point is that in this case there are few choices for $y$.

\begin{lemma}\label{lem:mixed-degrees}
For every $\eps>0$, uniformly for $1\le a\le X$,
\begin{equation}\label{eq:degree}
 \#\{w\in S:w\le X,\ a\mid w\}
 \ll_\eps a^\eps\left(\frac{X^\sigma}{a}+X^\beta+
                       \left(\frac Xa\right)^\alpha\right).
\end{equation}
\end{lemma}

\begin{proof}
For any fixed monic polynomial $f\in\Z[z]$ of degree $j\ge2$ with nonzero discriminant, Stewart \cite[Corollary~2, (43)]{Stewart} and the Chinese remainder theorem give, for every $\delta>0$,
\[
 \#\{z\bmod m:f(z)\equiv0\pmod m\}
 \le j^{\omega(m)}|\operatorname{disc} f|^{1/2}\ll_{f,\delta}m^\delta.
\]

It suffices to count pairs of nonnegative integers $x\ll X^\alpha$, $y\ll X^\beta$ satisfying $x^k\equiv-y^\ell-n\pmod a$. Group these pairs according to
\[
 t=\gcd(a,y^\ell+n)=\gcd(a,x^k).
\]
Fix $t\mid a$. Since $n\ne0$, the polynomial $z^\ell+n$ has nonzero discriminant. Thus $y$ lies in $O_\delta(t^\delta)$ residue classes modulo $t$.

For each such $y$ with $\gcd(a,y^\ell+n)=t$, put $d=\prod_{p^e\parallel t}p^{\lceil e/k\rceil}$, where $p^e\parallel t$ means that $p^e\mid t$ and $p^{e+1}\nmid t$. Then $d\ge t^\alpha$, and $t\mid x^k$ if and only if $d\mid x$. Writing $x=dz$ and dividing by $t$, we obtain
\[
 \frac{d^k}{t}\,z^k\equiv-\frac{y^\ell+n}{t}\pmod{a/t}.
\]
If $t<a$ and $z_0$ is one solution, then $z_0$ and $d^k/t$ are units modulo $a/t$, since the right-hand side is a unit. Thus $(zz_0^{-1})^k\equiv1\pmod{a/t}$ for every solution $z$. The root bound for $z^k-1$ gives $O_\delta((a/t)^\delta)$ classes for $z$. This also holds for $t=a$, when there is only one class modulo~$1$.

Let $N_t$ denote the number of pairs corresponding to $t$. Each class for $y$ contributes $O(X^\beta/t+1)$ values. Since $z\ll X^\alpha/d$, each class for $z$ contributes $O(X^\alpha t/(ad)+1)$ values. Thus
\[
 N_t\ll_\delta t^\delta\left(\frac{X^\beta}{t}+1\right)
 (a/t)^\delta\left(\frac{X^\alpha t}{ad}+1\right).
\]
Taking $\delta=\eps/2$ and using $d\ge t^\alpha$ and $\tau(a)\ll_\eps a^{\eps/2}$, we obtain
\[
 \sum_{t\mid a}N_t\ll_\eps a^\eps\max_{t\mid a}
 \left(\frac{X^\beta}{t}+1\right)
 \left(\frac{X^\alpha t^{1-\alpha}}{a}+1\right).
\]
On expanding, the first term is $X^\sigma/(at^\alpha)\le X^\sigma/a$. The other terms are at most $X^\beta$, $(X/a)^\alpha$ and $1$, respectively, since $1\le t\le a$. This proves \eqref{eq:degree}.
\end{proof}

To see why the term $(X/a)^\alpha$ arises in \eqref{eq:degree}, take $n=-1$ and restrict our attention to $y=1$. In this case $t=a$ and $x^k+y^\ell+n=x^k$. If $a$ is a perfect $k$-th power, exactly $\lfloor(X/a)^\alpha\rfloor$ of these positive values up to $X$ are multiples of $a$.

\begin{samepage}
\begin{proof}[Completion of the proof of Theorem~\ref{thm:mixed}]
The asymptotic for $S(X)$ was proved in Section~\ref{sec:equal-values}. Suppose $P=AB$ is nontrivial and $(P\setminus S)(X)=o(X^\sigma)$. By \eqref{eq:factor} and \eqref{eq:mixed-fixed}, both $A(T)$ and $B(T)$ are $o(T^\sigma)$.

To apply Lemma~\ref{lem:count-products} with $h=1$ and Corollary~\ref{cor:choices}(2), it remains to show that $Q_S(a;V)\ll V^\sigma U^{-\eta}$ for some $\eta>0$ whenever $U\le a<2U$ and $V=X/U\ge U$. Applying Lemma~\ref{lem:mixed-degrees} with $aV$ in place of $X$, we obtain
\begin{align*}
 Q_S(a;V)
 &\ll_\eps U^\eps\bigl((UV)^\sigma/U+(UV)^\beta+V^\alpha\bigr)\\
 &\ll_\eps V^\sigma U^\eps\bigl(U^{\sigma-1}+U^{\beta-\alpha}+U^{-\beta}\bigr).
\end{align*}
Since $0<\beta<\alpha\le1/2$, all three exponents of $U$ in parentheses are negative. Choosing $\eps$ sufficiently small gives the desired bound. Thus $(P\cap S)(X)=o(X^\sigma)$, which proves \eqref{eq:positive} for a single product set and hence for a finite union.
\end{proof}
\end{samepage}

Note that when $k=\ell$, we have $U^{\beta-\alpha}=1$, so the last estimate no longer suffices. We shall return to the case $k=\ell=2$ in Section~\ref{sec:prescribed}, using the fact that if a prime $p\equiv3\pmod4$ divides $x^2+y^2$, then $p^2\mid x^2+y^2$.

\section{Sieve estimates for shifted sets}\label{sec:sieve}

In this section, we prove Theorems~\ref{thm:primes} and~\ref{thm:app-prescribed}. Let us first consider the set $S$ of primes shifted by a nonzero integer $c$. To estimate $Q_S(r,s;T)$ for $r\ne s$, we need to count the positive integers $b\le T$ for which $rb-c$ and $sb-c$ are both prime. A standard upper bound sieve gives the desired estimate. With a slight modification, the same argument applies when both $rb-c$ and $sb-c$ have exactly $k$ prime factors, counted with multiplicity.

For Theorem~\ref{thm:app-prescribed}, we require all the prime factors of $rb-c$ and $sb-c$ to belong to $\mathcal T$. As observed after Corollary~\ref{cor:choices}, the resulting estimate for $Q_S(r,s;T)$ is insufficient when $\tau\ge1/2$. We shall explain in Section~\ref{sec:pairs} how to take advantage of the fact that we only need to count distinct products.

\subsection{A uniform sieve estimate for linear forms}\label{sec:linear}

We first deduce a useful variant of the Brun--Hooley upper bound sieve. In our application to almost primes, we need to allow each integer to lie in the excluded residue classes for a bounded number of primes.

Let $\mathcal A$ be a finite set and $\mathcal R$ a set of primes at most $z$, where $z\ge2$. For each $p\in\mathcal R$, let $\mathcal A_p\subseteq\mathcal A$ be the subset excluded by the sieve at $p$. Put $\Pi=\prod_{p\in\mathcal R}p$. For $d\mid\Pi$, write
\[
 \mathcal A_d=\bigcap_{p\mid d}\mathcal A_p,\qquad
 |\mathcal A_d|=g(d)|\mathcal A|+R_d,\qquad
 g(d)=\prod_{p\mid d}g(p),
\]
with $\mathcal A_1=\mathcal A$. Suppose that $0\le g(p)\le\min(1/2,K/p)$ for some fixed $K$. Write $\sigma=\sum_{p\in\mathcal R}g(p)$ and let $\nu(a)$ count the primes $p\in\mathcal R$ for which $a\in\mathcal A_p$. For every integer $j\ge0$ we have
\begin{equation}\label{eq:upper-sieve}
 \#\{a\in\mathcal A:\nu(a)\le j\}
 \ll_K (1+\sigma)^j
 \left(|\mathcal A|e^{-\sigma}+\sum_{\substack{d\mid\Pi\\d\le z}}|R_d|\right).
\end{equation}

For $j=0$ the Brun--Hooley sieve gives \eqref{eq:upper-sieve} with $\prod_{p\in\mathcal R}(1-g(p))$ in place of $e^{-\sigma}$. See Ford and Halberstam \cite{FordHalberstam} and Ford \cite[Theorem 2.4]{FordSieve}. The assumption on $g(p)$ is Ford's condition $(\Omega_0)$.

We give a short probabilistic argument to deduce the general case from the case $j=0$. For each prime $p\in\mathcal R$, independently omit $p$ from the sieve with probability $\theta=1/(1+\sigma)$. Then the probability that a given $a\in\mathcal A$ survives is precisely $\theta^{\nu(a)}$. In particular, each $a$ with $\nu(a)\le j$ survives with probability at least $\theta^j$.

On the other hand, applying the Brun--Hooley sieve to the remaining primes gives an upper bound for the expected number of survivors. Indeed, the sum of $|R_d|$ can only decrease, and by independence the expected value of the sieve product is
\[
 \prod_{p\in\mathcal R}\bigl(1-(1-\theta)g(p)\bigr)
 \le e^{-(1-\theta)\sigma}\le e^{1-\sigma}.
\]
Comparing the two bounds for the expectation and dividing by $\theta^j$ proves \eqref{eq:upper-sieve}.

We now apply \eqref{eq:upper-sieve} to a collection of linear forms. Let $\mathcal L$ be a set of primes satisfying
\begin{equation}\label{eq:app-harmonic}
 \sum_{\substack{p\le t\\p\in\mathcal L}}\frac1p
 =\alpha\log\log t+O(1)\qquad(t\ge3),
\end{equation}
where $0<\alpha\le1$. Recall that $p\parallel n$ means $p\mid n$ and $p^2\nmid n$. Excluding $n$ with $p\parallel n$ for some $p\in\mathcal L$ allows us to treat sums of two squares and integers with restricted prime factors simultaneously. Indeed, $p\parallel x^2+y^2$ is impossible if $p\equiv3\pmod4$. See also Kimmel and Kuperberg \cite[proof of Proposition~20]{KK}. Throughout this section, we take $T\ge3$ and write $\ell(T)=\log\log T$.

For $p\nmid D$ in the next lemma, each of the $h$ forms has a unique root modulo $p$, and these roots are distinct. The factor $D/\varphi(D)$ accounts for the primes dividing $D$.

\begin{lemma}\label{lem:app-sieve}
Let $\mathcal L$ satisfy \eqref{eq:app-harmonic} and fix $h\ge1$. Let $L_i(b)=u_i b+v_i$, $1\le i\le h$, be linear forms with integer coefficients such that $u_i>0$ and
\[
 D=\prod_i u_i\prod_{i<j}|u_i v_j-u_j v_i|\ne0.
\]
Fix $0<\xi\le1/8$ and an integer $j\ge0$. The number of positive integers $b\le T$ for which at most $j$ primes $p\in\mathcal L$ with $p\le T^\xi$ satisfy $p\parallel L_i(b)$ for some $i$ is
\begin{equation}\label{eq:coeff-sieve}
 \ll_{h,j,\xi,\mathcal L}
 \frac{T\,\ell(T)^j}{(\log T)^{h\alpha}}
 \left(\frac D{\varphi(D)}\right)^h.
\end{equation}
If $D\ll T^C$ for a fixed $C$, then $D/\varphi(D)\ll\ell(T)$, where the implied constant may depend on $C$ and the constant in $D\ll T^C$.
\end{lemma}

\begin{proof}
Take $\mathcal A=\N\cap[1,T]$, $z=T^\xi$ and
$\mathcal R=\{p\in\mathcal L:2h<p\le z,\ p\nmid D\}$.
For each $p\in\mathcal R$, let $\mathcal A_p$ be the set of $b\in\mathcal A$ for which $p\parallel L_i(b)$ for some $i$. Since $p\nmid D$, each form has a unique root modulo $p$ and these $h$ roots are distinct. Among the $p$ lifts of each root modulo $p^2$, exactly one is a root of the corresponding form modulo $p^2$. Thus we have to exclude $h(p-1)$ residue classes modulo $p^2$, and we may take $g(p)=h(p-1)/p^2$.

By the Chinese remainder theorem, $\mathcal A_d$ is specified by $d^2g(d)$ classes modulo $d^2$. Each contributes $|\mathcal A|/d^2+O(1)$ integers. Hence $|R_d|\ll d^2$ and the sum of $|R_d|$ in \eqref{eq:upper-sieve} is $O(z^3)=O(T^{3/8})$. By \eqref{eq:app-harmonic},
\[
 \sigma=h\alpha\log\log T-h\sum_{\substack{p\in\mathcal L\\p\le z,\,p\mid D}}\frac1p
        +O_{h,\xi,\mathcal L}(1).
\]
Since $1+\sigma\ll_h\ell(T)$ and $e^{1/p}\le(1-1/p)^{-1}$ for each prime $p$, \eqref{eq:coeff-sieve} follows from \eqref{eq:upper-sieve}.

Finally, suppose that $D\ll T^C$. By Mertens' theorem, the contribution of primes up to $\log(3T)$ to $D/\varphi(D)$ is $O(\ell(T))$. The remaining prime divisors of $D$ have reciprocal sum at most $\omega(D)/\log(3T)=O(1)$ and hence contribute a bounded factor.
\end{proof}

We apply the lemma to $L_i(b)=r_i b-c$ for distinct positive integers $r_i$ and $c\ne0$. For $k\ge0$ put
\[
 W_{\mathcal L,k,c}=\{n\in\N:n-c\ge1,\
       \#\{p\in\mathcal L:p\parallel n-c\}\le k\}.
\]
If $r_i b\in W_{\mathcal L,k,c}$ for every $i$, at most $hk$ primes $p\in\mathcal L$ satisfy $p\parallel r_i b-c$ for at least one $i$. For $r_i\le 2T$ we have $D\ll_{h,c} T^{h(h+1)/2}$. Thus \eqref{eq:coeff-sieve} with $j=hk$ and $\xi=1/8$ gives
\begin{equation}\label{eq:app-sieve}
 Q_{W_{\mathcal L,k,c}}(r_1,\ldots,r_h;T)
 \ll_{h,k,c,\mathcal L}
 \frac{T\ell(T)^{h(k+1)}}{(\log T)^{h\alpha}}.
\end{equation}
\subsection{Shifted primes and almost primes}\label{sec:primes}

In the case of $S_{k,c}$, the inclusion $S_{k,c}\subseteq W_{\Pp,k,c}$ already gives a useful estimate. However, in order to deal with the endpoint $\gamma=2$, we shall save a factor of $\ell(T)$ for each linear form in \eqref{eq:app-sieve}. When $k=1$, the following corollary recovers the classical upper bound for simultaneous prime values of two linear forms (see, for example, \cite[Theorem~2.5]{FordSieve}).

\begin{corollary}\label{lem:sieve}
Fix integers $k\ge1$ and $c\ne0$. For distinct positive integers $r,s$ put $D=|c|rs|r-s|$. Then
\begin{equation}\label{eq:fixedsieve}
 Q_{S_{k,c}}(r,s;T)\ll_{k,c}
 F_{k,2}(T)\left(\frac D{\varphi(D)}\right)^2,
 \qquad F_{k,2}(T)=\frac{T(\log\log T)^{2k-2}}{(\log T)^2}.
\end{equation}
In particular, uniformly for distinct $r,s\le 2U$ with $U\ge1$,
\begin{equation}\label{eq:unifsieve}
 Q_{S_{k,c}}(r,s;T)\ll_{k,c} F_{k,2}(T)\,\ell(3U)^2.
\end{equation}
\end{corollary}

\begin{proof}
Let $\xi=1/(8k)$. Suppose that $b>T^{1/8}+|c|$ and that $rb-c$ and $sb-c$ each have exactly $k$ prime factors, counted with multiplicity. Since each of these integers exceeds $(T^\xi)^k$, each has a prime factor larger than $T^\xi$. Consequently, at most $2(k-1)$ distinct primes up to $T^\xi$ divide $(rb-c)(sb-c)$. Applying Lemma~\ref{lem:app-sieve} with $\mathcal L=\Pp$ and $j=2(k-1)$ and adding the contribution of the $O_c(T^{1/8})$ smaller values of $b$, we obtain \eqref{eq:fixedsieve}.

If $r,s\le2U$, then $D\ll_c U^3$. In particular, the last assertion of Lemma~\ref{lem:app-sieve} with $3U$ in place of $T$ gives $D/\varphi(D)\ll_c\ell(3U)$. This proves \eqref{eq:unifsieve}.
\end{proof}

For fixed $r,s$, the bound in \eqref{eq:fixedsieve} is $O(F_{k,2}(T))$. Thus at $\gamma=2$ we obtain the following version of Theorem~\ref{thm:primes}. When $k=1$, the last assertion extends an observation of Elsholtz \cite[Remark~1.12]{Elsholtz} to finite unions and only requires that the ratio $T(X)/F_{1,2}(X)$ be unbounded.

\begin{proposition}\label{prop:exactprime}
Fix integers $k\ge1$ and $c\ne0$. For every finite union $R$ of nontrivial product sets,
\[
 (R\setminus S_{k,c})(X)=O(F_{k,2}(X))\quad\Longrightarrow\quad R(X)=O(F_{k,2}(X)).
\]
In particular, if $T\subseteq S_{k,c}$ and $\limsup_{X\to\infty} T(X)/F_{k,2}(X)=\infty$, then $T$ cannot agree with such a union outside a finite set.
\end{proposition}

\begin{proof}[Proof of Theorem~\ref{thm:primes} and Proposition~\ref{prop:exactprime}]
Let $S=S_{k,c}$ and $F=F_{k,\gamma}$. It suffices to consider a single product set $P=AB$ with $|A|,|B|\ge2$. Write $E=P\setminus S$. For fixed distinct $r,s$, \eqref{eq:fixedsieve} gives $Q_S(r,s;T)=O(F_{k,2}(T))$. As $F_{k,2}(T)=o(F(T))$ for $\gamma<2$, applying \eqref{eq:factor} to both factors gives
\[
 \begin{array}{ll}
 A(T),B(T)=o(F(T)) &\text{if }1\le\gamma<2\text{ and }E(T)=o(F(T)),\\
 A(T),B(T)=O(F(T)) &\text{if }\gamma=2\text{ and }E(T)=O(F(T)).
 \end{array}
\]

We shall verify \eqref{eq:sumcriterion} for both cases at once. The point is that the factor $\ell(3U)^2$ in \eqref{eq:unifsieve} depends only on $U$. Indeed, by \eqref{eq:unifsieve}, we may apply Lemma~\ref{lem:count-products} with $Z=\sqrt X$, $h=2$ and
\[
 \Psi(U,V)=F_{k,2}(V)\,\ell(3U)^2,\qquad V=X/U.
\]
To verify \eqref{eq:sumcriterion}, put $w(t)=\ell(3t)^{k-1}/\log(3t)$, so $F(t)\asymp t w(t)^\gamma$. Since $U\le V$ and $\sqrt X\le V\le X$, we have $w(V)\asymp w(X)$ and $w(V)\ll_k w(U)$ by eventual monotonicity. Consequently
\[
 \frac{F(U)\sqrt{F(V)\Psi(U,V)}}{F(X)}
 \ll w(U)^\gamma w(V)^{1-\gamma/2}\ell(3U)
 \ll w(U)^{1+\gamma/2}\ell(3U).
\]
In the last step we have used the fact that $1-\gamma/2\ge0$. For $U=2^i$, the last expression is $i^{-1-\gamma/2+o(1)}$ as $i\to\infty$, so the sum over $i$ converges. Thus \eqref{eq:sumcriterion} holds. Lemma~\ref{lem:count-products} now gives the desired bound for $(P\cap S)(X)$ in each case. Adding $E(X)$ proves both implications.

At $\gamma=1$ the perturbation assertion follows from Landau's theorem. At $\gamma=2$, agreement with $T$ outside a finite set would give $T(X)=O(F_{k,2}(X))$, contrary to the unboundedness of $T(X)/F_{k,2}(X)$.
\end{proof}

\begin{remark}\label{rem:simplerprime}
When $1<\gamma\le2$, there is a shorter proof. Since $\int_3^\infty F(t)t^{-2}\,dt<\infty$, the estimate $A(T)\ll F(T)$ and partial summation give $\sum_{a\in A}1/a<\infty$. For $a\le\sqrt X$ we have $F(X/a)\ll F(X)/a$. Summing $B(X/a)$ over these $a$ gives $o(F(X))$ for $\gamma<2$ and $O(F(X))$ for $\gamma=2$. Interchange $A$ and $B$ to count the remaining pairs. For $\gamma=1$ the integral diverges.
\end{remark}

\subsection{Restricted prime factors and sums of two squares}\label{sec:prescribed}

The sets in Theorem~\ref{thm:app-prescribed} and the shifts of sums of two squares satisfy the same type of divisibility restriction. Let $\mathcal L$ satisfy \eqref{eq:app-harmonic} with $0<\alpha<1$ and fix $c\in\Z\setminus\{0\}$. Put
\[
 W=W_{\mathcal L,0,c},\qquad F_\alpha(X)=\frac{X}{(\log(2X))^\alpha}.
\]
Thus $n\in W$ if $n-c\ge1$ and no prime in $\mathcal L$ divides $n-c$ exactly once.

\begin{proposition}\label{prop:app-restrictions}
For any $S\subseteq W$ and any nontrivial product set $P=AB$, we have
\[
 (P\setminus S)(X)=o(F_\alpha(X))
 \quad\Longrightarrow\quad P(X)=o(F_\alpha(X)).
\]
\end{proposition}

Before proving Proposition~\ref{prop:app-restrictions}, we deduce Theorem~\ref{thm:app-prescribed} and give an application to sums of two squares.

\begin{proof}[Proof of Theorem~\ref{thm:app-prescribed}]
Take $\mathcal L=\Pp\setminus\mathcal T$. By \eqref{eq:prescribed-harmonic} and Mertens' theorem, \eqref{eq:app-harmonic} holds with $\alpha=1-\tau$. No prime in $\mathcal L$ divides $n-c$ for $n\in S$, so $S\subseteq W$. Proposition~\ref{prop:app-restrictions} gives \eqref{eq:positive} for one product set and hence for finite unions.

To complete the proof, it suffices to show that $S(X)\asymp F_\alpha(X)$ along a sequence of $X$ tending to infinity. The assumption \eqref{eq:prescribed-harmonic} suggests that we first estimate a sum of reciprocals. Let $\mathcal Q$ denote the set of positive integers all of whose prime factors belong to $\mathcal T$. Since each positive integer $n$ can be written uniquely as $n=uv$ with $u\in\mathcal Q$ and all prime factors of $v$ in $\mathcal L$, we have
\[
 \log X\ll\sum_{n\le X}\frac1n
 \le\biggl(\sum_{\substack{u\in\mathcal Q\\u\le X}}\frac1u\biggr)
       \prod_{\substack{p\in\mathcal L\\p\le X}}\left(1-\frac1p\right)^{-1}.
\]
By \eqref{eq:app-harmonic} the product is $\asymp(\log X)^{1-\tau}$. This gives the lower bound in
\begin{equation}\label{eq:semigroup-sum}
 \sum_{\substack{u\in\mathcal Q\\u\le X}}\frac1u\asymp(\log X)^\tau.
\end{equation}
The upper bound follows from the Euler product over $p\in\mathcal T$ up to $X$ and \eqref{eq:prescribed-harmonic}.

If $\mathcal Q(X)=o(F_\alpha(X))$, partial summation would give
\[
 \sum_{\substack{u\in\mathcal Q\\u\le X}}\frac1u
 =\frac{\mathcal Q(X)}{X}+\int_1^X\frac{\mathcal Q(t)}{t^2}\,dt
 =o((\log X)^\tau),
\]
contrary to \eqref{eq:semigroup-sum}. Since $S(X)=\mathcal Q(X)+O_c(1)$ and $S(X)\le W(X)\ll F_\alpha(X)$ by \eqref{eq:coeff-sieve} for $b-c$, we have $0<\limsup S(X)/F_\alpha(X)<\infty$. The last assertion now follows from \eqref{eq:positive}.
\end{proof}

We next settle the case $k=\ell=2$ of the question of Hajdu and S\'ark\"ozy discussed in the introduction. Let $c\ne0$ be an integer and put $S=\{x^2+y^2+c:x,y\in\Z\}\cap\N$. We take $\mathcal L$ to be the set of primes congruent to $3$ modulo $4$. By the prime number theorem in arithmetic progressions, \eqref{eq:app-harmonic} holds with $\alpha=1/2$. If $p\in\mathcal L$ divides $x^2+y^2$, then $p$ divides both $x$ and $y$, so $p^2\mid x^2+y^2$. Thus $S\setminus\{c\}\subseteq W$. Applying Proposition~\ref{prop:app-restrictions}, we obtain \eqref{eq:positive} with $F(X)=X/\sqrt{\log X}$.

By the Landau--Ramanujan theorem \cite{Landau}, $S(X)\sim CX/\sqrt{\log X}$ for some $C>0$. Consequently, if we change $o(X/\sqrt{\log X})$ elements of $S$ up to $X$, then the resulting set cannot be written as a finite union of nontrivial product sets.

\subsection{A sieve for pairs of primes}\label{sec:pairs}

We now turn to the proof of Proposition~\ref{prop:app-restrictions}. Recall that when $\alpha\le1/2$, the estimate \eqref{eq:app-sieve} is insufficient to show that there are $o(F_\alpha(X))$ pairs $(a,b)\in A\times B$ with $ab\in S$ and $ab\le X$. However, we only need to count the number of distinct integers $ab$ with these properties. We explain how to make use of this observation.

We shall apply Lemma~\ref{lem:count-products} to deal with the case when $\min(a,b)$ is small. For the remaining products, let $p$ and $q$ be the largest prime divisors of $a$ and $b$, respectively, and write
\[
 ab=mpq,\qquad a=dp,\qquad b=(m/d)q,
\]
The idea is to count each triple $(m,p,q)$ only once, regardless of the number of choices of $d$. For example, if $p,q>3$, the two representations $(2p)(3q)$ and $(3p)(2q)$ give rise to the same triple $(6,p,q)$.

For fixed $m$ and $d$, the conditions $dp\in A$ and $(m/d)q\in B$ impose separate restrictions on $p$ and $q$. Thus we are led to estimate the number of pairs of primes $(p,q)\in\mathcal C\times\mathcal D$ such that $mpq\in W$. As $d$ varies, these Cartesian products need not be disjoint. In Section~\ref{sec:distinct}, we shall partition their union into disjoint Cartesian products.

The main feature of the following estimate is that the first term on the right-hand side of \eqref{eq:prime-pairs} is proportional to $|\mathcal C||\mathcal D|$. Thus its contribution after summing over the partition depends only on the size of the union. To estimate the contribution of the second term, we shall bound the number of parts in the partition using Lemma~\ref{lem:divisors}.

\begin{lemma}\label{lem:prime-pairs}
Fix $0<\eta<1$. Let $X$ be large. Suppose $m\in\N$, $m\le X$ and
\[
 \tfrac12\exp((\log X)^\eta)\le U\le V\le X.
\]
For any sets of primes $\mathcal C\subseteq[U,2U)$ and $\mathcal D\subseteq[V,2V)$, we have
\begin{equation}\label{eq:prime-pairs}
 \#\{(p,q)\in\mathcal C\times\mathcal D:mpq\in W\}
 \ll \frac{|\mathcal C||\mathcal D|}{(\log U)^{\alpha/10}}
       +UV\exp\bigl(-\tfrac12(\log U)^{4/5}\bigr).
\end{equation}
The implied constant may depend on $\eta,c$ and $\mathcal L$.
\end{lemma}

\begin{proof}
We first dispose of the pairs for which $mpq-c$ is divisible by the square of a prime in a suitable range. Let
\[
 y=\exp((\log U)^{4/5}),\qquad z=\exp((\log U)^{9/10}),\qquad
 \mathcal R=\{\ell\in\mathcal L:y<\ell\le z,\ \ell\nmid mc\}.
\]
If $mpq\in W$ and $\ell\in\mathcal R$ divides $mpq-c$, then $\ell^2\mid mpq-c$. For fixed $p$ the congruence $mpq\equiv c\pmod{\ell^2}$ determines a single residue class for $q$, since $p\ge U>z$. Thus the number of pairs with such a square divisor is
\[
 \ll U\sum_{\ell\in\mathcal R}(V/\ell^2+1)
 \ll UV/y+Uz\ll UV/\sqrt y.
\]
Thus it remains to count the pairs $(p,q)\in\mathcal C\times\mathcal D$ for which $mpq-c$ is not divisible by any prime in $\mathcal R$.

We apply the Brun--Hooley sieve with $\mathcal A=\mathcal C\times\mathcal D$. For each $\ell\in\mathcal R$, let $\mathcal A_\ell$ consist of the pairs satisfying $mpq\equiv c\pmod\ell$. With $\Pi=\prod_{\ell\in\mathcal R}\ell$, put
\[
 \mathcal M=\{d\in\N:d\mid\Pi,\ d\le z\},
 \qquad
 N_d=\#\{(p,q)\in\mathcal A:mpq\equiv c\pmod d\}.
\]
For $d\in\mathcal M$, the congruence $mpq\equiv c\pmod d$ determines the residue class of $q$ from that of $p$ by the permutation $a\mapsto c(ma)^{-1}$ of the reduced residue classes modulo $d$. We therefore take $g(d)=1/\varphi(d)$ for $d\mid\Pi$. The prime divisors of $mc$ above $y$ have reciprocal sum $O_c((\log X)/y)=o(1)$ by the lower bound on $U$. Thus \eqref{eq:app-harmonic} gives
\begin{equation}\label{eq:pair-mass}
 \sigma=\sum_{\ell\in\mathcal R}\frac1{\ell-1}
 =\alpha\log\frac{\log z}{\log y}+O(1)
 =\frac{\alpha}{10}\log\log U+O(1).
\end{equation}
By \eqref{eq:pair-mass}, the main term in \eqref{eq:upper-sieve} with $j=0$ and $K=2$ is $\ll|\mathcal C||\mathcal D|/(\log U)^{\alpha/10}$. It remains to prove
\begin{equation}\label{eq:pair-remainders}
 \sum_{d\in\mathcal M}\left|N_d-\frac{|\mathcal C||\mathcal D|}{\varphi(d)}\right|
 \ll UV/\sqrt y.
\end{equation}

Note that we have made no assumption on the distribution of the primes in $\mathcal C$ and $\mathcal D$ in arithmetic progressions. The key is to use the large sieve to estimate the sum in \eqref{eq:pair-remainders}. For each $a\bmod d$, let $C_d(a)$ be the number of elements of $\mathcal C$ congruent to $a$ modulo $d$, and put
\[
 E_{\mathcal C}(d)=\sum_{a\bmod d}\left|C_d(a)-\frac{|\mathcal C|}{d}\right|^2.
\]
Define $D_d(a)$ and $E_{\mathcal D}(d)$ similarly. All the primes in either set are coprime to $d$. Using the permutation above and subtracting the means over the reduced residue classes, we obtain
\[
 N_d-\frac{|\mathcal C||\mathcal D|}{\varphi(d)}
 =\sum_{\substack{a\bmod d\\(a,d)=1}}
 \left(C_d(a)-\frac{|\mathcal C|}{\varphi(d)}\right)
 \left(D_d(c(ma)^{-1})-\frac{|\mathcal D|}{\varphi(d)}\right).
\]
By Cauchy--Schwarz, the absolute value of this sum is at most $E_{\mathcal C}(d)^{1/2}E_{\mathcal D}(d)^{1/2}$. Indeed, the sum of the squared deviations of $C_d(a)$ over the reduced residue classes is minimized when we subtract $|\mathcal C|/\varphi(d)$. In particular, we obtain an upper bound if we subtract $|\mathcal C|/d$ and sum over all residue classes. The same observation applies to $D_d(a)$.

We follow the argument of S\'ark\"ozy \cite[Section 5, (16)--(17)]{SarkozySieve} for composite moduli. It is important here to keep the factor $1/d$ in Parseval's identity. Let $f(t)=\sum_{p\in\mathcal C}e^{2\pi i pt}$. Grouping the fractions $a/d$ according to their denominators in lowest terms, we obtain
\[
 E_{\mathcal C}(d)=\frac1d\sum_{a=1}^{d-1}|f(a/d)|^2
 =\frac1d\sum_{\substack{k\mid d\\k>1}}\ \sum_{\substack{1\le a<k\\(a,k)=1}}|f(a/k)|^2.
\]
Since $d$ has no prime factor at most $y$, every denominator $k$ in this sum exceeds $y$. For each such $k$ the sum of the weights over $d$ is at most
$\sum_{d\le z,\,k\mid d}1/d\ll(\log z)/y$. The large sieve inequality for reduced fractions \cite[Chapter 7]{IK} now gives
\[
 \sum_{d\in\mathcal M}E_{\mathcal C}(d)
 \ll \frac{\log z}{y}(U+z^2)|\mathcal C|\ll U^2/\sqrt y,
\]
since $z^2\le U$ for $U$ sufficiently large. Similarly, $\sum_{d\in\mathcal M}E_{\mathcal D}(d)\ll V^2/\sqrt y$. Applying the Cauchy--Schwarz inequality once more, this time to the sum over $d$, we obtain \eqref{eq:pair-remainders}. This completes the proof of the lemma since $1/\sqrt y=\exp(-\tfrac12(\log U)^{4/5})$.
\end{proof}

\subsection{Bounding the number of smooth divisors}\label{sec:smooth}

Let us return to the factorization $ab=mpq$ in Section~\ref{sec:pairs}. We need to bound the number of possible choices for $d=a/p$. Since $p$ is the largest prime divisor of $a$, each prime divisor of $d$ is at most $p$. Thus it suffices to count the $p$-smooth divisors of $m$.

Recall that a positive integer is said to be \emph{$y$-smooth} if all its prime factors are at most $y$. Let $v_p(n)$ denote the exponent of $p$ in $n$. We write $n_y=\prod_{p\le y}p^{v_p(n)}$ for the $y$-smooth part of $n$ and $D_y(n)=\tau(n_y)$ for the number of $y$-smooth divisors of $n$. For the rest of this section, let
\[
 L=\log X,\qquad H=\log\log X,\qquad Y=\exp(L^{\alpha/8}).
\]

\begin{lemma}\label{lem:divisors}
All but $o(F_\alpha(X))$ integers $n\in W\cap[1,X]$ satisfy
\begin{equation}\label{eq:typical-divisors}
 D_y(n)\le 2(\log y)^{3/4}\qquad(Y\le y\le 2X).
\end{equation}
\end{lemma}

\begin{proof}
We choose $3/4$ because it exceeds $\log 2$ and is smaller than the exponent $4/5$ in \eqref{eq:prime-pairs}. Since $2^t-1=t\log 2+O(t^2)$ as $t\to0$, we can fix $0<t<1$ with $\kappa=3t/4-(2^t-1)>0$.

Fix $y\ge Y$ and let $w(v)$ be the indicator of the condition that no prime in $\mathcal L$ divides $v$ exactly once. To estimate the $t$-th moment of $D_y$ on $W$, we apply the Nair--Tenenbaum theorem in the form given by Henriot \cite[Corollary~2]{Henriot} (see also \cite[p.~375]{HenriotErratum}) to $n,n-c$ and the multiplicative function $H_y(u,v)=D_y(u)^t w(v)$. The growth conditions hold uniformly in $y$, since $H_y(u,v)\le\tau(u)^t\le 2^{t\Omega(u)}$ and $\tau(u)^t\ll_\eps u^\eps$ for every $\eps>0$.

Consider $M<n\le2M$ with $M$ sufficiently large in terms of $c$. The product $n(n-c)$ is primitive with discriminant $c^2\ne0$. The primes dividing $2c$ contribute a bounded factor. For $p\le M$ with $p\nmid 2c$, the two forms have distinct roots modulo $p$, so the local factor is
\[
 \left(1-\frac2p\right)\left(1+\frac{H_y(p,1)}p\right)\left(1+\frac{H_y(1,p)}p\right)
 =1+\frac{(2^t-1)\mathbf 1_{p\le y}-\mathbf 1_{p\in\mathcal L}}p+O(p^{-2}).
\]
Thus \eqref{eq:app-harmonic} and Mertens' theorem give
\[
 \sum_{\substack{M<n\le2M\\n\in W}}D_y(n)^t
 =\sum_{M<n\le2M}H_y(n,n-c)
 \ll \frac{M}{(\log M)^\alpha}(\log y)^{2^t-1}.
\]
Summing over dyadic intervals down to $\sqrt X$ and using $D_y(n)^t\ll n^{1/4}$ for $n\le\sqrt X$, we obtain
\[
 \sum_{\substack{n\le X\\n\in W}}D_y(n)^t\ll F_\alpha(X)(\log y)^{2^t-1}.
\]

To obtain a bound valid simultaneously for all $Y\le y\le 2X$, put $y_i=Y^{2^i}$ for $i\ge0$, stopping at the first $i$ with $y_i\ge2X$. Since $\log y_i=2^i\log Y$, Markov's inequality bounds the number of $n\in W\cap[1,X]$ with $D_{y_i}(n)>(\log y_i)^{3/4}$ for some $i$ by
\[
 O\biggl(F_\alpha(X)\sum_{i\ge0}(\log y_i)^{-\kappa}\biggr)
 =O\bigl(F_\alpha(X)(\log Y)^{-\kappa}\bigr)=o(F_\alpha(X)).
\]
For each remaining $n$ and $y_i\le y\le y_{i+1}$, we have
\[
 D_y(n)\le D_{y_{i+1}}(n)\le(\log y_{i+1})^{3/4}\le2(\log y)^{3/4}.\qedhere
\]
\end{proof}

\subsection{Counting distinct products}\label{sec:distinct}

We are now ready to complete the proof of Proposition~\ref{prop:app-restrictions}. We shall use Lemma~\ref{lem:divisors} twice. First, it bounds the number of choices for $d$ in the factorization $ab=mpq$. Second, it implies that the integers in the final sum have $O(\log\log X)$ distinct prime divisors. Thus each of these integers arises from at most $O((\log\log X)^2)$ triples $(m,p,q)$.

\begin{proof}[Proof of Proposition~\ref{prop:app-restrictions}]
Write $F=F_\alpha$ and suppose $(P\setminus S)(X)=o(F(X))$. We need only show that $(P\cap S)(X)=o(F(X))$. Applying \eqref{eq:coeff-sieve} to $b-c$ with $j=0$ and $\xi=1/8$ gives
\begin{equation}\label{eq:prelim-size}
 P(4X)\le W(4X)+(P\setminus S)(4X)\ll F(X).
\end{equation}

We first consider the representations $ab$ for which $\min(a,b)\le Z$, where $Z=\exp(L^{\alpha/4})$. For distinct positive integers $r,s\le2T$, it follows from Lemma~\ref{lem:app-sieve} that
\[
 Q_S(r,s;T)\ll T\ell(T)^2/(\log T)^{2\alpha}=o(F(T)).
\]
Thus $A(T),B(T)=o(F(T))$ by \eqref{eq:factor}. We apply Lemma~\ref{lem:count-products} with $h=2$. For $U\le Z$ and $V=X/U$, we have $\log V\asymp L$, so we may take $\Psi(U,V)=VH^2/(\log X)^{2\alpha}$ in \eqref{eq:pair}. Using the trivial bound $F(U)\ll U$, we see that the sum in \eqref{eq:sumcriterion} is
\[
 \ll \sum_{U\le Z} U\left(\frac{V}{L^\alpha}
                    \frac{VH^2}{L^{2\alpha}}\right)^{1/2}
 \ll \frac{XH\log Z}{L^{3\alpha/2}}=o(F(X)).
\]
We may therefore restrict attention to representations with
\begin{equation}\label{eq:both-large}
 \min(a,b)>\exp(L^{\alpha/4}).
\end{equation}

Now let $n=ab\in S\cap[1,X]$ with $a,b$ satisfying \eqref{eq:both-large}. By Lemma~\ref{lem:divisors}, we may assume that $n$ satisfies \eqref{eq:typical-divisors}, since $S\subseteq W$ and we can afford to discard $o(F(X))$ distinct integers. We claim that both $a$ and $b$ have a prime divisor greater than $Y$. Indeed, if $a$ were $Y$-smooth, then
\[
 \log a\le\Omega(n_Y)\log Y\le D_Y(n)\log Y
 \le 2(\log Y)^{7/4}<L^{\alpha/4},
\]
contrary to \eqref{eq:both-large}. The same argument applies to $b$.

Let $p$ and $q$ be the largest prime divisors of $a$ and $b$, respectively. By symmetry it suffices to treat $p\le q$. Write
\[
 n=mpq,\qquad a=dp,\qquad b=(m/d)q.
\]
Let $p,q$ lie in dyadic intervals $[U,2U),[V,2V)$ with $Y/2\le U\le V$. Then $m\le X/(UV)$ and $m$ satisfies \eqref{eq:typical-divisors} since $m\mid n$. As $d$ is a $p$-smooth divisor of $m$ and $p<2U$, we have $d\mid m_{2U}$.

Fix $U,V$ and such an $m$. For every $d\mid m_{2U}$ put
\[
 \mathcal C_d=\{p\in\Pp\cap[U,2U):dp\in A\},\qquad
 \mathcal D_d=\{q\in\Pp\cap[V,2V):(m/d)q\in B\}.
\]
Every pair $(p,q)$ arising from a representation under consideration belongs to
\[
 \mathcal E_m(U,V)=\bigcup_{d\mid m_{2U}}\mathcal C_d\times\mathcal D_d.
\]
Note that in the definition of $\mathcal E_m(U,V)$, we no longer require $p$ and $q$ to be the largest prime divisors of $a$ and $b$. However, each pair in this larger set still gives an integer $mpq\in P$ with $mpq\le4mUV\le4X$. This is why we estimated $P(4X)$ in \eqref{eq:prelim-size}.

We would like to apply Lemma~\ref{lem:prime-pairs} to the above union. A direct summation over $d$ may count the same pair $(p,q)$ many times. To avoid this, for each prime $p\in[U,2U)$, consider the set $I=\{d:d\mid m_{2U},\ p\in\mathcal C_d\}$. Let $\mathcal C_I^*$ consist of all primes giving rise to the same set $I$. The pairs in $\mathcal E_m(U,V)$ with first coordinate in $\mathcal C_I^*$ form precisely the Cartesian product
\[
 \mathcal C_I^*\times\left(\bigcup_{d\in I}\mathcal D_d\right).
\]
These Cartesian products are pairwise disjoint. By \eqref{eq:typical-divisors}, there are at most $2^{D_{2U}(m)}\le\exp(O((\log U)^{3/4}))$ choices for $I$. Since $3/4<4/5$, we may apply Lemma~\ref{lem:prime-pairs} with $\eta=\alpha/8$ to each of these products and sum the resulting estimates to obtain
\begin{equation}\label{eq:disjoint-pairs}
 \#\{(p,q)\in\mathcal E_m(U,V):mpq\in S\}
 \ll \frac{|\mathcal E_m(U,V)|}{(\log U)^{\alpha/10}}
       +UV\exp\bigl(-\tfrac14(\log U)^{4/5}\bigr).
\end{equation}

Finally, we sum \eqref{eq:disjoint-pairs} over the dyadic intervals for $p$ and $q$ and over all $m\le X/(UV)$ satisfying \eqref{eq:typical-divisors}. To estimate the sum of the first terms, observe that if $(p,q)\in\mathcal E_m(U,V)$, then $n'=mpq\in P\cap[1,4X]$ and
\[
 \omega(n')\le\omega(m)+2\ll H,
\]
since $2^{\omega(m)}\le D_{2X}(m)\le2(\log(2X))^{3/4}$. Given $n'$, there are therefore $O(H^2)$ choices for the ordered pair $(p,q)$, and each choice uniquely determines $U,V$ and $m$. It follows from \eqref{eq:prelim-size} that
\[
 \sum_{U,V,m}|\mathcal E_m(U,V)|\ll H^2 P(4X)\ll H^2 F(X).
\]
Since $\log U\gg L^{\alpha/8}$, the contribution of the first terms in \eqref{eq:disjoint-pairs} is $O(H^2 L^{-\alpha^2/80}F(X))=o(F(X))$. For the error terms, note that for each of the $O(L^2)$ pairs of dyadic intervals there are at most $X/(UV)$ choices of $m$. Thus their total contribution is $O(XL^2\exp(-c_0L^{\alpha/10}))=o(F(X))$ for some $c_0>0$. This finishes the proof of Proposition~\ref{prop:app-restrictions}.
\end{proof}

\section{Polynomials linear in one variable}\label{sec:one-variable}

In this section, we prove Theorem~\ref{thm:fixed-divisor}. We first make a few observations concerning the set of positive values of $xg(y)+1$, where $g\in\Z[y]$ has degree $d\ge2$. For each $y\in\Z$ with $g(y)\ne0$, as $x$ runs through $\Z$, the positive values of $xg(y)+1$ form an arithmetic progression with first term $1$ and common difference $|g(y)|$. Thus
\[
 S=\bigcup_{c\in C}(1+c\Z_{\ge0}),\qquad C=\{|g(y)|:y\in\Z,\ g(y)\ne0\}.
\]
As we observed in the introduction, any finite union of these arithmetic progressions is multiplicatively reducible. In fact, we can approximate $S$ quite well by such a union. To see this, for $Y\ge\min C$, let
\[
 C_Y=C\cap[1,Y],\qquad S^{(Y)}=\bigcup_{c\in C_Y}(1+c\Z_{\ge0}),
 \qquad q_Y=1+\operatorname{lcm}\{c:c\in C_Y\}.
\]
Since $q_Y\equiv1\pmod c$ for every $c\in C_Y$, we have $q_Y S^{(Y)}\subseteq S^{(Y)}$. In particular,
\[
 S^{(Y)}=\{1,q_Y\}S^{(Y)}.
\]
On the other hand, since $1\in S^{(Y)}$, each progression with common difference $c>Y$ contributes at most $(X-1)/c$ additional elements up to $X$. Thus for every $X\ge1$,
\[
 \frac{(S\triangle S^{(Y)})(X)}{X}
 \le\sum_{\substack{c\in C\\c>Y}}\frac1c
 \ll_g Y^{1/d-1}.
\]
The last estimate follows by summing over dyadic intervals, since $C(t)\ll_g t^{1/d}$.

For example, when $g(y)=y^2+2$, we have $(S\triangle S^{(Y)})(X)\ll X/\sqrt Y$. Thus, given any $\eps>0$, we can find a nontrivial product set $AB$ such that $(S\triangle AB)(X)\le\eps X$ for every $X\ge1$. We shall show that for each fixed choice of $A$ and $B$, we have $(S\triangle AB)(X)\gg_{A,B}X/\log X$ for all sufficiently large $X$.

The starting point of our proof is the simple observation that if a prime $p$ belongs to $AB$, then $p\in A$ or $p\in B$. In particular, for any fixed $a\in A$ and $b\in B$, we have
\[
 p\in AB\quad\Longrightarrow\quad ap\in AB\ \text{or}\ bp\in AB.
\]
Consequently, if $p\in S$ but $ap,bp\notin S$, then at least one of $p,ap,bp$ belongs to $S\triangle AB$. It would therefore suffice to find $\gg X/\log X$ such primes up to $X$. As we shall see, congruence conditions sometimes prevent us from doing so. In these cases, we shall consider suitable multiples of primes instead.

\subsection{The fixed divisor and the exceptional cases}

It is convenient to prove a more general result in which we replace $1$ by a nonzero integer $h$ and allow $g$ to be a polynomial in several variables. Let $g\in\Z[y_1,\ldots,y_r]$ be a nonzero polynomial. We denote its fixed divisor by $D$ and write
\[
 D=\gcd\{g(\mathbf y):\mathbf y\in\Z^r\},\qquad
 \mathcal D=\{|g(\mathbf y)|/D:\mathbf y\in\Z^r,\ g(\mathbf y)\ne0\}.
\]
We assume that for some $\delta>0$,
\begin{equation}\label{eq:thin}
 \mathcal D(Z)\ll_g Z^{1-\delta}\qquad(Z\ge2).
\end{equation}
Note that \eqref{eq:thin} holds for every polynomial in one variable of degree at least two. More generally, if $g$ has degree $d>r$ and its homogeneous part of degree $d$ is positive definite, then $|g(\mathbf y)|\le DZ$ implies $\|\mathbf y\|\ll_g Z^{1/d}$. Thus $\mathcal D(Z)\ll_g Z^{r/d}$ in this case.

\begin{theorem}\label{thm:general-linear}
Assume \eqref{eq:thin}. Let $h\in\Z\setminus\{0\}$ be coprime to every nonzero value of $g$. Put
\[
 S=\{xg(\mathbf y)+h:x\in\Z,\ \mathbf y\in\Z^r\}\cap\N.
\]
Every nontrivial product set $AB$ satisfies $(S\triangle AB)(X)\gg_{S,A,B}X/\log X$ unless one of the following conditions holds.
\begin{enumerate}
\item[\rm(i)] $1\in\mathcal D$.
\item[\rm(ii)] $D$ is even, $h\equiv1+D\pmod{2D}$ and $2\in\mathcal D$.
\end{enumerate}
In either exceptional case, $S$ agrees with a nontrivial product set outside a finite set.
\end{theorem}

Taking $r=h=1$ in Theorem~\ref{thm:general-linear}, we obtain Theorem~\ref{thm:fixed-divisor}. Indeed, when $h=1$, case {\rm(ii)} cannot occur and case {\rm(i)} simply means that $|g(\mathbf y)|=D$ for some $\mathbf y\in\Z^r$. As another application, \eqref{eq:distance} holds for the set of positive values of $x(y_1^{2k}+\cdots+y_r^{2k}+2)+1$ whenever $2k>r$, since the coefficient of $x$ assumes both values $2$ and $3$ and is always at least $2$.

We first deal with the two exceptional cases. Since $x$ runs through all the integers, we have
\begin{equation}\label{eq:union-linear}
 S=\bigcup_{d\in\mathcal D}\{n\in\N:n\equiv h\pmod{Dd}\}.
\end{equation}
If $g(\mathbf y)=0$, the only value is $h$, which already belongs to the union when positive. All the progressions lie in the same residue class modulo $D$. In case {\rm(i)}, $S$ consists of all positive integers in this class, so $S=\{1,1+D\}S$.

Before considering case {\rm(ii)}, we make an observation which will also be useful later. For any positive integer $M$, there exists $d\in\mathcal D$ relatively prime to $M$. Indeed, we may assume that $M>1$. For each prime $q\mid M$, the definition of $D$ allows us to choose $\mathbf y_q\in\Z^r$ with $v_q(g(\mathbf y_q))=v_q(D)$. By the Chinese remainder theorem, we can choose $\mathbf y$ congruent to $\mathbf y_q$ modulo $q^{v_q(D)+1}$ in each coordinate for every $q\mid M$. Then $d=|g(\mathbf y)|/D$ has the desired property.

In case {\rm(ii)}, let $U$ be the set of positive integers congruent to $1+D$ modulo $2D$ and put $V=S\setminus U$. Since $2\in\mathcal D$, we have $U\subseteq S$. Every element of $V$ is congruent to $1$ modulo $2D$. Taking an odd $d\in\mathcal D$ in \eqref{eq:union-linear} and applying the Chinese remainder theorem shows that $V$ is infinite. The congruences give $UV\subseteq U$, so
\[
 S\cup\{1\}=(U\cup\{1\})(V\cup\{1\}).
\]
For instance, $g(y)=2(y^2+2)$ and $h=-1$ give case {\rm(ii)} with $D=2$.

For the rest of this section, we assume that neither {\rm(i)} nor {\rm(ii)} holds. We shall first prove a lemma on multiples of primes and then consider separately the cases when $D$ is odd and when $D$ is even.

\subsection{Congruence conditions on multiples of primes}

Given a positive integer $c$ and at most two positive integers $e$ distinct from $c$, we would like to find many primes $p$ such that $cp\in S$ and $ep\notin S$ for each of these $e$. Let us return to the example $g(y)=y^2+2$ and $h=1$. Since $S$ contains every positive integer congruent to $1$ modulo $2$ or $3$, the condition $ep\notin S$ forces $e$ to be even for $p>3$. Furthermore, if the two choices of $e$ occupy the two nonzero residue classes modulo $3$, then one of the two products $ep$ must be congruent to $1$ modulo $3$.

For a prime $q\ge5$, we can always avoid two given nonzero residue classes modulo $q$. We shall impose congruence conditions at the primes up to a sufficiently large constant $z$ and use \eqref{eq:thin} to deal with the remaining moduli.

We first estimate the contribution from large moduli. Fix $e\in\N$. If $ep\in S$, then $Dd\mid ep-h$ for some $d\in\mathcal D$. We claim that for $z\ge2$,
\begin{equation}\label{eq:large-moduli}
 \#\{p\le X:Dd\mid ep-h\text{ for some }d\in\mathcal D,\ d>z\}
 \ll_{g,e,h} \frac{X}{\log X}z^{-\delta/2}+X^{1-\delta/2}.
\end{equation}
Here and below $p$ denotes a prime. Apart from the possible solution $ep=h$, we have $d\le (e+|h|)X$. Since $\gcd(d,h)=1$, the congruence $ep\equiv h\pmod d$ either has no solution or specifies a single reduced residue class for $p$ modulo $d$. For $d\le\sqrt X$ the Brun--Titchmarsh inequality \cite[Theorem~4.2]{FordSieve} bounds the contribution by
\[
 \ll \frac X{\log X}\sum_{\substack{d\in\mathcal D\\d>z}}\frac1{\varphi(d)}
 \ll \frac X{\log X} z^{-\delta/2},
\]
using $1/\varphi(d)\ll_\delta d^{-1+\delta/2}$ and summing \eqref{eq:thin} over dyadic intervals. For larger $d$ we count all integers in each class, obtaining
\[
 \ll\sum_{\substack{d\in\mathcal D\\\sqrt X<d\le(e+|h|)X}}(X/d+1)\ll X^{1-\delta/2}.
\]

We are now ready to state the lemma. In view of the above example, we impose the conditions at $2$ and $3$ by specifying the residue class of $p$ modulo $12D$.

\begin{lemma}\label{lem:linear-primes}
Let $S,D,\mathcal D,h$ be as above, with $1\notin\mathcal D$. Let $c\in\N$ and let $E\subseteq\N\setminus\{c\}$ have at most two elements. Suppose that an integer $t$ coprime to $12D$ satisfies $ct\equiv h\pmod D$ and, for each $e\in E$,
\begin{align}
 et&\not\equiv h\pmod{3D} &&\text{if }3\nmid h,\label{eq:three}\\
 et&\not\equiv h\pmod{2D} &&\text{if }2\nmid h.\label{eq:two}
\end{align}
If $2\notin\mathcal D$, it suffices in \eqref{eq:two} to require $et\not\equiv h\pmod{4D}$ when $2\nmid h$. Then for all sufficiently large $X$ there are $\gg X/\log X$ primes $p\le X$ such that
\begin{equation}\label{eq:prime-multiples}
 p\equiv t\pmod{12D},\qquad cp\in S,\qquad ep\notin S\quad(e\in E).
\end{equation}
The implied constant may depend on $g,h,c,E$ and $t$.
\end{lemma}

\begin{proof}
By the observation made after \eqref{eq:union-linear}, we can choose $d_0\in\mathcal D$ relatively prime to $6Dc\prod_{e\in E}|e-c|$. We first impose the congruences
\[
 p\equiv t\pmod{12D},\qquad cp\equiv h\pmod{d_0}.
\]
By the Chinese remainder theorem, these congruences determine a reduced residue class modulo $12Dd_0$. Since $ct\equiv h\pmod D$ and $(d_0,D)=1$, we have $cp\equiv h\pmod{Dd_0}$ and hence $cp\in S$. Moreover, if $q\mid d_0$ is prime, then $ep\not\equiv h\pmod q$ for each $e\in E$, since $q\nmid h(e-c)$.

Next, fix $z\ge5$. For each prime $5\le q\le z$ with $q\nmid d_0h$, we impose the additional conditions
\begin{equation}\label{eq:avoid-linear}
 ep\not\equiv h\pmod{Dq}\qquad(e\in E)
\end{equation}
on $p$. Note that we need not consider primes dividing $h$, since none of them divides any $d\in\mathcal D$. If $q\nmid D$, at most two nonzero residue classes modulo $q$ are excluded. If $q\mid D$, there are $q$ possible lifts of the prescribed class modulo $q^{v_q(D)}$ to a class modulo $q^{v_q(D)+1}$. Again, at most two are excluded. Indeed, for $ep\equiv h\pmod{Dq}$ we must have $q\nmid e$, in which case each $e$ excludes at most one lift.

For fixed $z$, the Chinese remainder theorem combines the allowed classes into reduced residue classes of a fixed modulus. By the prime number theorem in arithmetic progressions, the number of primes $p\le X$ in these classes is at least
\begin{equation}\label{eq:primes-ap}
 C\frac{X}{\log X}\prod_{5\le q\le z}\left(1-\frac{2}{q-1}\right)
 \gg \frac{X}{(\log z)^2\log X}
\end{equation}
for all sufficiently large $X$ depending on $z$. Here $C>0$ is independent of $z$, the product runs over primes $q$, and the last estimate follows from Mertens' theorem.

Suppose $ep\in S$ for one of these primes $p$. By \eqref{eq:union-linear} we have $Dd\mid ep-h$ for some $d\in\mathcal D$. No prime $q$ with $5\le q\le z$ divides $d$, by \eqref{eq:avoid-linear}, the choice of $d_0$ and the fact that $\gcd(d,h)=1$. Similarly, \eqref{eq:three} excludes $3\mid d$, and \eqref{eq:two} excludes $2\mid d$ whenever the corresponding condition is required. If we use the weaker condition modulo $4D$, we obtain $4\nmid d$ and already know $2\notin\mathcal D$. Since $1\notin\mathcal D$, it follows that $d>z$.

It remains to exclude the primes counted in \eqref{eq:large-moduli} for some $e\in E$. Since $z^{-\delta/2}=o((\log z)^{-2})$, we may first choose $z$ sufficiently large and then take $X$ sufficiently large in terms of $z$ so that we exclude at most half the lower bound in \eqref{eq:primes-ap}. This proves the lemma.
\end{proof}

We explain how we shall use Lemma~\ref{lem:linear-primes}. Suppose, for the sake of contradiction, that \eqref{eq:distance} fails for a nontrivial product set $AB$. Then along a sequence of $X$ tending to infinity, we have
\begin{equation}\label{eq:linear-error}
 (S\triangle AB)(X)=o(X/\log X).
\end{equation}
For any fixed $c,E,t$ satisfying the assumptions of Lemma~\ref{lem:linear-primes}, we can find arbitrarily large primes satisfying \eqref{eq:prime-multiples} with $AB$ in place of $S$. Indeed, apply the lemma with $X/\max(\{c\}\cup E)$ in place of $X$. This gives $\gg X/\log X$ primes $p$ for which all the prescribed multiples are at most $X$. For each $m\in\{c\}\cup E$, the map $p\mapsto mp$ is injective. By \eqref{eq:linear-error}, we therefore lose only $o(X/\log X)$ primes if we require all these multiples to lie outside $S\triangle AB$.

\subsection{Odd fixed divisors}\label{sec:odd}

\begin{proof}[Proof of Theorem~\ref{thm:general-linear} for odd $D$]
Assume \eqref{eq:linear-error}. We first give sufficient conditions for the existence of arbitrarily large primes $p$ satisfying
\begin{equation}\label{eq:pattern}
 cp\in AB,\qquad ep\notin AB\quad(e\in E).
\end{equation}
Let $c$ be coprime to $D$ and let $E$ consist of at most two even positive integers distinct from $c$. We claim that \eqref{eq:pattern} holds for arbitrarily large primes if the elements of $E$ occupy at most one nonzero residue class modulo $3$. If $3\mid Dh$, we can omit this restriction.

Choose an odd integer $t$ with $ct\equiv h\pmod D$. Since all $e\in E$ are even, \eqref{eq:two} holds whenever required. If $3\nmid Dh$, our assumption on $E$ excludes at most one of the two nonzero classes for $t$ modulo $3$ in \eqref{eq:three}. If $3\mid h$, either nonzero class works. If $3\mid D$, at most two of the three lifts of $t$ from modulus $D$ to modulus $3D$ are excluded. Thus we can choose $t$ coprime to $12D$ satisfying the hypotheses of Lemma~\ref{lem:linear-primes}. The claim follows from that lemma and the argument after \eqref{eq:linear-error}.

In particular, taking $c=2$ and $E=\varnothing$, we see that $2p\in AB$ for some prime $p$. Thus at least one of $A$ and $B$ contains an even integer. We distinguish two cases.

\emph{Case 1. Exactly one of $A$ and $B$ contains an even integer.} Without loss of generality, assume that every element of $B$ is odd. Fix an even integer $a\in A$ and an integer $b\in B$ with $b>1$. Choose $c\in\{2,4,8,16\}$ different from $a$ such that $a$ and $cb$ are congruent modulo $3$ if neither is divisible by $3$. This is possible since each nonzero residue class modulo $3$ occurs twice among these four powers of $2$.

By the claim, there is a prime $p>3$ satisfying \eqref{eq:pattern} with $E=\{a,cb\}$. Since $cp\in AB$ and the elements of $B$ are odd, the factor belonging to $B$ must be either $1$ or $p$. In the former case $cp\in A$ and hence $cbp\in AB$. In the latter case $p\in B$ and hence $ap\in AB$. Both cases contradict \eqref{eq:pattern}.

\emph{Case 2. Both $A$ and $B$ contain even integers.} Let $a\in A$ and $b\in B$ be any two even integers. Observe that \eqref{eq:pattern} is impossible for $c=1$ and $E=\{a,b\}$, since $p\in AB$ implies that $ap\in AB$ or $bp\in AB$. By the claim, we must have $3\nmid Dh$, and $a,b$ must occupy the two distinct nonzero residue classes modulo $3$. Fixing first $a$ and then $b$, we see that all even elements of $A$ are congruent modulo $3$, and similarly for $B$. Interchanging $A$ and $B$ if necessary, we may assume that
\[
 a\equiv2\pmod3\quad(a\in A\text{ even}),\qquad
 b\equiv1\pmod3\quad(b\in B\text{ even}).
\]
In particular, neither $A$ nor $B$ contains a multiple of $6$.

Fix an even $a\in A$. With $c=1$ and $E=\{a\}$, the claim gives $p\in AB$ but $ap\notin AB$. Thus $p\notin B$, so $p\in A$ and $1\in B$. By symmetry $1\in A$, and hence $A\cup B\subseteq AB$.

We next determine the possible representations of $6p$ and $24p$ in $AB$. For $u\in\{2,8\}$ and $p>3$, we claim that
\[
 3up\in AB,\quad up\notin AB
 \quad\Longrightarrow\quad u\in A,\quad 3p\in B.
\]
Indeed, in any such representation the factor divisible by $3$ must be odd, since neither $A$ nor $B$ contains a multiple of $6$. The other factor is $u$ or $up$. Since $A\cup B\subseteq AB$ and $up\notin AB$, it must be $u$. Now $u\equiv2\pmod3$, so $u\in A$ and $3p\in B$.

We now apply \eqref{eq:pattern} twice. Since $\gcd(D,6)=1$, we can first take $c=6$ and $E=\{2\}$. The implication just proved with $u=2$ gives $2\in A$. Next take $c=24$ and $E=\{8,6\}$, which is allowed since $3\mid6$. For this new prime $p$, we have $24p\in AB$ but $8p,6p\notin AB$. Taking $u=8$, we obtain $3p\in B$. Since $2\in A$, this contradicts $6p\notin AB$.
\end{proof}

\subsection{Even fixed divisors}

\begin{proof}[Proof of Theorem~\ref{thm:general-linear} for even $D$]
Assume \eqref{eq:linear-error}. Let $m=1$ if $3\mid D$ and $m=3$ otherwise. Then $\gcd(m,D)=1$. We shall use $m\mid ab$ to satisfy the congruence condition \eqref{eq:three} at $3$. Write $A^*=A\setminus\{1\}$ and $B^*=B\setminus\{1\}$.

We first claim that for any $a\in A^*$ and $b\in B^*$ with $m\mid ab$, we have
\begin{equation}\label{eq:opposite}
 \{a\bmod 2D,b\bmod 2D\}=\{1,1+D\}.
\end{equation}
Take $c=1$ and $E=\{a,b\}$. If we could choose $t$ as in Lemma~\ref{lem:linear-primes}, we would obtain $p\in AB$ with $ap,bp\notin AB$, which is impossible. We show that such a choice of $t$ exists whenever \eqref{eq:opposite} fails.

Since $D$ is even and $\gcd(h,D)=1$, both lifts of $h$ modulo $D$ to residue classes modulo $2D$ are coprime to $2D$. For $e\in E$, the congruence $et\equiv h\pmod{2D}$ can exclude a lift only if $e\equiv1\pmod D$. The two possibilities $e\equiv1$ and $e\equiv1+D$ modulo $2D$ exclude different lifts, since $h$ is odd. Thus at least one lift remains if \eqref{eq:opposite} fails.

We can impose \eqref{eq:three} independently. If $3\mid D$, at most two of the three lifts modulo $3D$ are forbidden. Otherwise $3\mid ab$, so at most one of $a,b$ can exclude a nonzero residue class modulo $3$ when $3\nmid h$. The Chinese remainder theorem now gives an integer $t$ coprime to $12D$ satisfying both conditions, a contradiction.

Next, we show that $h\equiv1\pmod D$. By \eqref{eq:opposite}, each element of $A^*\cup B^*$ divisible by $m$ is congruent to $1$ modulo $D$, as we see by pairing it with any element of the other set. Taking $c=m$ and $E=\varnothing$ in Lemma~\ref{lem:linear-primes}, we obtain $mp=ab\equiv h\pmod D$ with $a\in A$ and $b\in B$. If $a,b>1$, then \eqref{eq:opposite} gives $mp\equiv1\pmod D$. If one factor is $1$, then the other is divisible by $m$, giving the same conclusion.

We now consider the elements $mp\in AB$ congruent to $1$ modulo $2D$. Since $\gcd(m,2D)=1$, we can apply Lemma~\ref{lem:linear-primes} with $c=m$, $E=\varnothing$ and $mt\equiv1\bmod 2D$. This gives a prime $p_0$ such that
\[
 mp_0\in AB,\qquad mp_0\equiv1\pmod{2D}.
\]
In any representation of $mp_0$ with both factors greater than one, \eqref{eq:opposite} would give $mp_0\equiv1+D\bmod 2D$. Thus $mp_0$ belongs to $A$ or $B$, say $A$. Applying \eqref{eq:opposite} to $mp_0$ and each $b\in B^*$ gives $b\equiv1+D\bmod 2D$. Consequently, for every prime $p$,
\[
 mp\in AB,\quad mp\equiv1\pmod{2D}\quad\Longrightarrow\quad mp\in A.
\]

To complete the proof, fix $b\in B^*$. In view of the preceding implication, it suffices to find a prime $p$ such that $mp\equiv1\pmod{2D}$, $mp\in AB$ and $mbp\notin AB$. Indeed, we would have $mp\in A$ and hence $mbp\in AB$, a contradiction.

We apply Lemma~\ref{lem:linear-primes} with $c=m$, $E=\{mb\}$ and $mt\equiv1\pmod{2D}$. If $3\mid D$, at most one lift modulo $3D$ violates \eqref{eq:three}. Otherwise $m=3$ and \eqref{eq:three} holds automatically whenever it is required.

It remains to check the condition at $2$. Since $h\equiv1\pmod D$, there are two possibilities. If $h\equiv1\pmod{2D}$, then $mbt\equiv1+D\not\equiv h\pmod{2D}$. If $h\equiv1+D\pmod{2D}$, the exclusion of case {\rm(ii)} gives $2\notin\mathcal D$. Since $mb$ is odd, at most one of the two lifts of $t$ modulo $4D$ satisfies $mbt\equiv h\pmod{4D}$. We can therefore impose the weaker condition modulo $4D$ in Lemma~\ref{lem:linear-primes}. In either case, the lemma and \eqref{eq:linear-error} give the desired prime $p$. This completes the proof of Theorem~\ref{thm:general-linear}.
\end{proof}

\section{Concluding remark}\label{sec:additive}

As we mentioned in the introduction, Ostmann conjectured that if we change finitely many elements of the set of primes, then the resulting set is additively irreducible. This is usually referred to as the inverse Goldbach problem. Green and Harper \cite[Conjecture~1.5 and Theorem~1.8]{GreenHarper} showed that their inverse large sieve conjecture for two sets would imply Ostmann's conjecture.

Suppose that $A+B$ agrees with the set of primes outside a finite set and $|A|,|B|\ge2$. Croot, Mao, Pohoata, and the second author \cite[Corollary~1.9]{CMPY} showed that, for each sufficiently large $X$, each of $A$ and $B$ contains many integers up to $X$ of the form $m\pm x^2$, where $m$ and the sign may depend on $X$ and the summand. Leonetti \cite{LeonettiGoldbach} improved the bounds on the counting functions of the summands and obtained quantitative results for sums of three or more sets. A recent preprint of OpenAI \cite{OpenAIGoldbach} claims a proof of Ostmann's conjecture.

In view of Theorem~\ref{thm:primes} with $k=\gamma=1$, it seems natural to ask whether we can change $o(X/\log X)$ elements of the set of primes up to $X$ and still obtain an additively irreducible set. We propose the following stronger conjecture.

\begin{conjecture}\label{conj:additive}
For every finite union $R\subseteq\N$ of nontrivial sumsets,
\[
 (R\setminus\Pp)(X)=o(X/\log X)\quad\Longrightarrow\quad R(X)=o(X/\log X).
\]
\end{conjecture}

In particular, the conjecture would imply that every $o(X/\log X)$ perturbation of the set of primes is additively irreducible. More generally, by the prime number theorem, the same would hold for any $T\subseteq\Pp$ with $\limsup_{X\to\infty}T(X)/\Pp(X)>0$.

As in Section~\ref{sec:count}, it suffices to consider a single sumset. We point out that the conjecture follows easily from the sieve estimate in Section~\ref{sec:linear} if one of the summands is finite.

Indeed, suppose that $R=A+B\subseteq\N$ with $|A|,|B|\ge2$. As in Section~\ref{sec:additive-results}, we may assume that $A,B\subseteq\Z_{\ge0}$. Let $E=R\setminus\Pp$ and suppose that $E(X)=o(X/\log X)$. Fix distinct $r,s\in A$. For each $b\in B\cap[0,X]$, either $b+r$ or $b+s$ lies in $E$, or both are prime. In the latter case, if $b>X^{1/8}$, neither prime has a prime divisor at most $X^{1/8}$. Applying Lemma~\ref{lem:app-sieve} to the forms $b+r,b+s$ with $\mathcal L=\Pp$, $j=0$ and $\xi=1/8$, and including the $O(X^{1/8})$ smaller values of $b$, we obtain
\[
 |B\cap[0,X]|\le E(X+r)+E(X+s)
 +O_{r,s}\left(\frac{X}{(\log X)^2}\right)
 =o\left(\frac{X}{\log X}\right).
\]
If $A$ is finite, then $R(X)\le |A|\,|B\cap[0,X]|=o(X/\log X)$, as desired. By symmetry, the same holds if $B$ is finite.

When both summands are infinite, there are two difficulties in adapting our arguments. First, the $\Pp(X)(\Pp(X)-1)$ ordered pairs of distinct primes up to $X$ give at most $2X$ distinct differences. Thus $K_{\Pp}(X)\gg X/(\log X)^2$, and the hypothesis \eqref{eq:add-cond} of Theorem~\ref{thm:add-limit} is far from being satisfied.

Second, in the proof of Theorem~\ref{thm:primes}, we made essential use of the fact that $ab\le X$ implies $\min(a,b)\le\sqrt X$. In the additive setting, both $a$ and $b$ can be of order $X$ even when $a+b\le X$. It would be interesting to find a way to bound the number of distinct sums in this range.

\medskip
\noindent{\bf AI disclosure statement.} The authors acknowledge the use of ChatGPT by OpenAI to assist in exploring and refining some of the arguments presented in this paper. All mathematical arguments and results were independently verified by the authors, who take full responsibility for the content of the paper.


\begin{thebibliography}{99}
\bibitem{BHP} G. Batta, L. Hajdu, and A. Pongr\'acz, On Diophantine graphs, \emph{J. Lond. Math. Soc. (2)} \textbf{111} (2025), no. 5, Paper No. e70163.
\bibitem{Bienvenu} P.-Y. Bienvenu, Metric decomposability theorems on sets of integers, \emph{Bull. Lond. Math. Soc.} \textbf{55} (2023), no. 6, 2653--2659.
\bibitem{BD} Y. Bugeaud and A. Dujella, On a problem of Diophantus for higher powers, \emph{Math. Proc. Cambridge Philos. Soc.} \textbf{135} (2003), no. 1, 1--10.
\bibitem{BG} Y. Bugeaud and K. Gyarmati, On generalizations of a problem of Diophantus, \emph{Illinois J. Math.} \textbf{48} (2004), no. 4, 1105--1115.
\bibitem{CG} J. Cilleruelo and M. Z. Garaev, Concentration of points on two and three dimensional modular hyperbolas and applications, \emph{Geom. Funct. Anal.} \textbf{21} (2011), no. 4, 892--904.
\bibitem{CMPY} E. Croot, J. Mao, C. Pohoata, and C. H. Yip, A sharp inverse theorem for the quadratic large sieve, preprint (2026), \href{https://arxiv.org/abs/2607.15311v3}{arXiv:2607.15311v3}.
\bibitem{Dujella} A. Dujella, \emph{Diophantine $m$-tuples and elliptic curves}, Developments in Mathematics, vol. 79, Springer, Cham, 2024.
\bibitem{Elsholtz} C. Elsholtz, Multiplicative decomposability of shifted sets, \emph{Bull. Lond. Math. Soc.} \textbf{40} (2008), no. 1, 97--107.
\bibitem{ElsholtzSurvey} C. Elsholtz, A survey on additive and multiplicative decompositions of sumsets and of shifted sets, in \emph{Combinatorial Number Theory and Additive Group Theory}, Adv. Courses Math. CRM Barcelona, Birkh\"auser, Basel, 2009, 213--231.
\bibitem{EN} P. Erd\H{o}s and D. J. Newman, Bases for sets of integers, \emph{J. Number Theory} \textbf{9} (1977), no. 4, 420--425.
\bibitem{FordSieve} K. Ford, \href{https://ford126.web.illinois.edu/sieve2023.pdf}{\emph{Sieve methods}}, lecture notes, University of Illinois Urbana--Champaign, Spring 2023.
\bibitem{FordHalberstam} K. Ford and H. Halberstam, The Brun--Hooley sieve, \emph{J. Number Theory} \textbf{81} (2000), no. 2, 335--350.
\bibitem{GreenHarper} B. Green and A. J. Harper, Inverse questions for the large sieve, \emph{Geom. Funct. Anal.} \textbf{24} (2014), 1167--1203.
\bibitem{Gyarmati} K. Gyarmati, On a problem of Diophantus, \emph{Acta Arith.} \textbf{97} (2001), no. 1, 53--65.
\bibitem{GyS1} K. Gyarmati and A. S\'ark\"ozy, On reducible and primitive subsets of $\mathbb F_p$, I, \emph{Integers} \textbf{15A} (2015), Paper No. A6.
\bibitem{GyS2} K. Gyarmati and A. S\'ark\"ozy, On reducible and primitive subsets of $\mathbb F_p$, II, \emph{Q. J. Math.} \textbf{68} (2017), no. 1, 59--77.
\bibitem{GSS} K. Gyarmati, A. S\'ark\"ozy, and C. L. Stewart, On shifted products which are powers, \emph{Mathematika} \textbf{49} (2002), 227--230.
\bibitem{GS} K. Gyarmati and C. L. Stewart, On powers in shifted products, \emph{Glas. Mat. Ser. III} \textbf{42(62)} (2007), no. 2, 273--279.
\bibitem{HS1} L. Hajdu and A. S\'ark\"ozy, On multiplicative decompositions of polynomial sequences, I, \emph{Acta Arith.} \textbf{184} (2018), 139--150.
\bibitem{HS2} L. Hajdu and A. S\'ark\"ozy, On multiplicative decompositions of polynomial sequences, II, \emph{Acta Arith.} \textbf{186} (2018), 191--200.
\bibitem{HS3} L. Hajdu and A. S\'ark\"ozy, On multiplicative decompositions of polynomial sequences, III, \emph{Acta Arith.} \textbf{193} (2020), 193--216.
\bibitem{Henriot} K. Henriot, Nair--Tenenbaum bounds uniform with respect to the discriminant, \emph{Math. Proc. Cambridge Philos. Soc.} \textbf{152} (2012), no. 3, 405--424.
\bibitem{HenriotErratum} K. Henriot, Nair--Tenenbaum uniform with respect to the discriminant---Erratum, \emph{Math. Proc. Cambridge Philos. Soc.} \textbf{157} (2014), no. 2, 375--377.
\bibitem{IK} H. Iwaniec and E. Kowalski, \emph{Analytic Number Theory}, American Mathematical Society Colloquium Publications, vol. 53, American Mathematical Society, Providence, RI, 2004.
\bibitem{KK} N. Kimmel and V. Kuperberg, Positive density for consecutive runs of sums of two squares, \emph{J. Inst. Math. Jussieu} \textbf{24} (2025), no. 5, 1995--2046.
\bibitem{KST} T. K\H{o}v\'ari, V. T. S\'os, and P. Tur\'an, On a problem of K. Zarankiewicz, \emph{Colloq. Math.} \textbf{3} (1954), 50--57.
\bibitem{Landau} E. Landau, \"Uber die Einteilung der positiven ganzen Zahlen in vier Klassen nach der Mindestzahl der zu ihrer additiven Zusammensetzung erforderlichen Quadrate, \emph{Arch. Math. Phys. (3)} \textbf{13} (1908), 305--312.
\bibitem{Leonetti} P. Leonetti, Almost all sets of nonnegative integers and their small perturbations are not sumsets, \emph{Proc. Amer. Math. Soc.} \textbf{151} (2023), no. 9, 3681--3689.
\bibitem{LeonettiGoldbach} P. Leonetti, On the inverse Goldbach problem, preprint (2026), \href{https://arxiv.org/abs/2610.15758v2}{arXiv:2610.15758v2}.
\bibitem{OpenAIGoldbach} OpenAI, The additive indecomposability of the primes, preprint (September 24, 2026), \href{https://github.com/openai/math/tree/main/preprints/the-additive-indecomposability-of-the-primes-September-24-2026}{available online}.
\bibitem{Petridis} G. Petridis, New proofs of Pl\"unnecke-type estimates for product sets in groups, \emph{Combinatorica} \textbf{32} (2012), no. 6, 721--733.
\bibitem{SarkozySieve} A. S\'ark\"ozy, A note on the arithmetic form of the large sieve, \emph{Studia Sci. Math. Hungar.} \textbf{27} (1992), 83--95.
\bibitem{SS} A. S\'ark\"ozy and E. Szemer\'edi, A n\'egyzetsz\'amok sorozat\'ar\'ol [On the sequence of squares], \emph{Mat. Lapok} \textbf{16} (1965), 76--85 (Hungarian).
\bibitem{Shkredov} I. D. Shkredov, On an application of higher energies to Sidon sets, \emph{Combinatorica} \textbf{43} (2023), 329--345.
\bibitem{Stewart} C. L. Stewart, On the number of solutions of polynomial congruences and Thue equations, \emph{J. Amer. Math. Soc.} \textbf{4} (1991), no. 4, 793--835.
\bibitem{TaoDoubling} T. Tao, Noncommutative sets of small doubling, \emph{European J. Combin.} \textbf{34} (2013), 1459--1465.
\bibitem{Tenenbaum} G. Tenenbaum, \emph{Introduction to Analytic and Probabilistic Number Theory}, 3rd ed., Graduate Studies in Mathematics, vol. 163, American Mathematical Society, Providence, RI, 2015.
\bibitem{Wirsing} E. Wirsing, Das asymptotische Verhalten von Summen \"uber multiplikative Funktionen, II, \emph{Acta Math. Acad. Sci. Hungar.} \textbf{18} (1967), 411--467.
\bibitem{YipBipartite} C. H. Yip, Multiplicatively reducible subsets of shifted perfect $k$th powers and bipartite Diophantine tuples, \emph{Acta Arith.} \textbf{218} (2025), no. 3, 251--271.
\bibitem{YipPerturb} C. H. Yip, Multiplicative irreducibility of small perturbations of the set of shifted $k$-th powers, \emph{Combinatorica} \textbf{46} (2026), Paper No. 1.
\end{thebibliography}
\end{document}